\documentclass[12pt]{amsart}
\usepackage{amsmath, amsthm, amsfonts, amssymb, graphicx, hyperref, bm,verbatim,mathrsfs,siunitx,natbib,tikz-cd,mathabx,mathtools,dsfont}
\usepackage{tikz}
\usetikzlibrary{decorations.pathreplacing,arrows.meta}
\usepackage{stmaryrd,enumerate}
\theoremstyle{plain}
\usepackage{geometry}
\newtheorem{thm}{Theorem}[section]
\newtheorem{lem}[thm]{Lemma}
\newtheorem{prop}[thm]{Proposition}
\newtheorem{cor}[thm]{Corollary}

\newtheorem*{rem}{Remark}

\newtheorem{fact}{Fact}

\numberwithin{sublem}{thm} 
\numberwithin{equation}{section}
\renewcommand{\mod}[1]{\  (\text{mod }{#1})}
\renewcommand*{\d}{\, \textup{d}}

\newcommand{\rad}{\operatorname{rad}}
\newcommand{\e}{\varepsilon}
\newcommand{\Mod}[1]{\ (\mathrm{mod}\ #1)}
\renewcommand{\mod}[1]{\ \mathrm{mod}\ #1}
\numberwithin{equation}{section}
\makeatletter
\@namedef{subjclassname@2020}{%
  \textup{2020} Mathematics Subject Classification}
\makeatother
\usepackage[T1]{fontenc}
\numberwithin{equation}{section}
\let\underbrace\LaTeXunderbrace

\begin{document}
\title[Normalised Prime Gaps under EH]{Limit Points of Normalised Prime Gaps Under the Elliott--Halberstam Conjecture}
\author{Cheuk Fung (Joshua) Lau}
\address{Mathematical Institute, University of Oxford, Radcliffe Observatory Quarter, Woodstock Rd, Oxford OX2 6GG, UK}
\email{joshua.cf.lau@gmail.com}
\begin{abstract}
Assume the Elliott--Halberstam conjecture. For $0 \le a<b$ and all sufficiently large $X$,
a positive proportion of primes $p \in (X,2X]$ satisfy $a\log p < p^+-p< b\log p$, where $p^+$ is the
next prime after $p$. Therefore, every
non-negative real number is a limit point of the normalised gaps between consecutive primes,
answering a question of Erd\H{o}s (1955) under this hypothesis. We adapt the sieve weights of
OpenAI (2026) and derive a contradiction by inductively bounding weighted prime counts along two chains of intervals.
\end{abstract}
\maketitle
\tableofcontents

\section{Introduction}
Let $p_n$ denote the $n$th prime. By the Prime Number Theorem, $p_{n+1}-p_n$ is asymptotically $\log p_n$ on average. In this paper, we consider the sequence of \emph{normalised prime gaps} $(p_{n+1}-p_n)/\log p_n$. 
Cram\'{e}r's model suggests that for $0 \le a<b$,
\begin{align*}
    \frac1N \#\left\{ n \le N:\frac{p_{n+1}-p_n}{\log p_n} \in [a,b] \right\} \sim \int_a^b e^{-u} \d u,
\end{align*}
as $N \to \infty$.
This can be shown using Gallagher's result \cite{gallagher_distribution_1976} assuming a sufficiently uniform version of the Hardy--Littlewood prime $k$-tuple conjecture.
Let $\mathbb{L}$ denote the set of limit points of the sequence $\{(p_{n+1}-p_n)/\log p_n\}_{n=1}^\infty$ in the extended half line $[0,\infty]$. Erd\H{o}s \cite{Erdos1955PrimeDistribution} conjectured that $\mathbb{L}=[0,\infty]$, which is also listed as Erd\H{o}s Problem \#5 on the Erd\H{o}s Problems website\footnote{See Thomas Bloom's \emph{Erd\H{o}s Problems},
\url{https://www.erdosproblems.com/}.}, maintained by Thomas Bloom.
A result of Westzynthius \cite{Westzynthius1931Verteilung} shows that $\infty \in \mathbb{L}$ (i.e. prime gaps are large infinitely often), and Goldston, Pintz, Y\i{}ld\i{}r\i{}m \cite{GoldstonPintzYildirim2009PrimesInTuples} showed that $0 \in \mathbb{L}$ (i.e. prime gaps are small infinitely often). Apart from $0$ and $\infty$, it is not known if any other explicitly specified non-negative real number lies in $\mathbb{L}$.

Though we are stuck in this direction, many authors studied whether $\mathbb{L}$ intersects non-trivially with subsets of $\mathbb{R}^+$. Erd\H{o}s \cite{Erdos1955PrimeDistribution} and Ricci \cite{Ricci1956Recherches} showed that $\mathbb{L}$ has positive Lebesgue measure, and Goldston and Ledoan \cite{GoldstonLedoan2015LimitPoints} extended their methods to show that $\mathbb{L} \cap [1/8,2] \ne \emptyset$. Applying the work of Zhang \cite{Zhang2014BoundedGaps}, Pintz \cite{Pintz2016PolignacNumbers} showed that $[0,a] \subseteq \mathbb{L}$ for some ineffective constant $a>0$.

There is also a lot of research done on the Lebesgue measure of $\mathbb{L} \cap [0,T]$. Hildebrand and Maier \cite{HildebrandMaier1988PrimeGaps} showed that there is a constant $c>0$ such that $\mu(\mathbb{L} \cap [0,T]) \ge cT$ for all sufficiently large $T$. Banks, Freiberg, and Maynard \cite{BanksFreibergMaynard2016LimitPoints} showed that this holds with $c=1/8-o(1)$. This was subsequently improved to $c=1/4-o(1)$ by Pintz \cite{Pintz2018NormalizedPrimeGaps}, and to $c=1/3$ by Merikoski \cite{merikoski_limit_2020}. More recently, a Lean formalisation maintained by Lin \cite{Lin26} gives $c=25/74-o(1)$. Assuming a modified form of the Elliott--Halberstam conjecture for some $\sigma \in (2/3,1)$, Benatar
\cite[Proposition~1.2]{Benatar2021Polignac} obtained
$c=2/3-o(1)$.

We prove a stronger, quantitative form of Erd\H{o}s’s conjecture under the following consequence of the
Elliott--Halberstam conjecture \cite{elliott1970conjecture}. We assume that for every fixed $0<\sigma<1$ and $A>0$,
\begin{align} \label{eqn:elliothalberstam}
    \sum_{q \le X^\sigma} \mu^2(q) \max_{\substack{a \Mod{q}\\ (a,q)=1}} \Bigg| \sum_{\substack{X<n \le 2X\\ n \equiv a \Mod{q}}} \Lambda_{\mathbb{P}}(n)-\frac{X}{\varphi(q)} \Bigg| \ll_{\sigma,A} \frac{X}{(\log X)^A}, \tag{\textrm{EH}}
\end{align}
where we write $\Lambda_{\mathbb{P}}(n)=\mathds{1}_{n \text{ prime}} \log n$.
\begin{thm}\label{thm:mainthm}
    Assume \eqref{eqn:elliothalberstam}. Let $\lambda,\delta>0$. Then for all sufficiently large $X$ in terms of $\lambda$ and $\delta$, we have
    \begin{align*}
        \#\left\{ X<p \le 2X: \left| \frac{p^+-p}{\log p}-\lambda \right|<\delta \right\} \gg_{\lambda,\delta} \frac{X}{\log X}.
    \end{align*}
\end{thm}
\begin{cor} \label{cor:maincor}
    Assume \eqref{eqn:elliothalberstam}. For each $\lambda \in \mathbb{R}^+$, there exists a strictly increasing sequence of integers $(n_j)_{j \ge 1}$ with $n_1 \ge 2$ such that
    \begin{align*}
        \lim_{j \to \infty} \frac{p_{n_j+1}-p_{n_j}}{\log p_{n_j}}=\lambda.
    \end{align*}
    Combined with the results of Westzynthius \cite{Westzynthius1931Verteilung} and Goldston--Pintz--Y\i{}ld\i{}r\i{}m \cite{GoldstonPintzYildirim2009PrimesInTuples}, this shows that $\mathbb{L}=[0,\infty]$.
\end{cor}

\section{Outline} \label{sec:outline}
In this section, we sketch the proof of a weaker version of Theorem \ref{thm:mainthm}: let $\lambda,\delta>0$. For all sufficiently large $X$ in terms of $\lambda$ and $\delta$,
\begin{align*}
        \#\left\{ X<p \le 2X: \left| \frac{p^+-p}{\log p}-\lambda \right|<\delta \right\} >0.
\end{align*}
Suppose, to the contrary, that for some $\lambda,\delta>0$, there is a sequence $X \to \infty$ such that for all $p \in (X,2X]$,
\begin{align*}
    \left| \frac{p^+-p}{\log p} -\lambda \right| \ge \delta.
\end{align*}
For $N$ sufficiently large in terms of $\lambda$ and $\delta$ and a constant $c>0$, define the (fixed) intervals $A_0,A_1$ centred on $c$ and $c+\lambda$ respectively, and intervals $S_1,S_2,\ldots,S_{2N}$ defined as in the diagram below. Choose the widths below $\delta/4$, small enough to make the intervals disjoint and to satisfy the inductive estimates below.
\begin{center}
\begin{tikzpicture}[
    x=2cm, y=1cm,
    interval/.style={line width=2.6pt,line cap=round},
    gap/.style={thick,decorate,
        decoration={brace,mirror,amplitude=4pt}}
]
    \colorlet{ink}{red!85!black}
    \colorlet{measure}{blue!65!cyan}

    % Horizontal line
    \draw[semithick] (-.35,0) -- (5.58,0);

    % Each row specifies the two centers, their labels,
    % the interval half-width, and the distance label.
    \foreach \a/\b/\L/\R/\w/\dist in {
        0/1/A_0/A_1/.25/\lambda,
        1.83/2.17/S_1/S_2/.12/\frac{\lambda}{N},
        2.66/3.34/S_3/S_4/.12/\frac{2\lambda}{N},
        4.3/5.3/S_{2N-1}/S_{2N}/.12/\lambda
    }{
        % Red intervals and blue centers
        \foreach \x/\lab in {\a/\L,\b/\R}{
            \draw[ink,interval] (\x-\w,0) -- (\x+\w,0);
            \fill[measure] (\x,0) circle (1.35pt);
            \node[ink] at (\x,.36) {$\lab$};
        }

        % Underbraces and distances
        \draw[measure,gap] (\a,-.54) -- (\b,-.54);
        \node[measure,font=\small] at ({(\a+\b)/2},-1)
            {distance: $\dist$};
    }

    % Ellipsis
    \node[ink] at (3.75,.36) {$\cdots$};

    % Position labels
    \node[measure] at (0,-.28) {$c$};
    \node[measure] at (1,-.28) {$c+\lambda$};

    % Dashed vertical lines
    \foreach \k in {2,3}
        \draw[measure,densely dashed]
            (\k,-.26) -- (\k,.56)
            node[above] {$c+\k\lambda$};

    % Arrow and annotation
    \draw[measure,thick,-{Stealth}]
        (3.53,-.54) -- (4.11,-.54);

    \node[measure,font=\small,align=center]
    at (3.82,1.6)
    {The distance between interval centres\\
     increases from pair to pair.};
\draw[measure,thick,line cap=round,
      dash pattern=on 0pt off 2.2pt]
    (4.8,-.26) -- (4.8,.56)
    node[above,text depth=0pt] {$c+(N+1)\lambda$};
\end{tikzpicture}
\end{center}
Let $\mathcal{I}$ be the collection of intervals $A_0$, $A_1$, and all the intervening intervals in the diagram (the black bits), and let
\begin{align*}
    \mathcal{H} := \bigcup_{I \in \mathcal{I} \setminus\{A_0,A_1\}} (I \log X \cap \mathbb{Z}).
\end{align*}
The idea is to define a (normalised) weight $w(m) \ge 0$ favouring integers $m \in (X,2X]$ for which $m+h$ is composite for every $h \in \mathcal{H}$. To do this, note that we want our weight to resemble
\begin{align*}
    \mathds{1}_{m+h \text{ composite }\forall h \in \mathcal{H}}=\prod_{h \in \mathcal{H}} \left( 1-\mathds{1}_{m+h \text{ prime}} \right)=\sum_{B \subseteq \mathcal{H}} (-1)^{|B|} \prod_{h \in B} \mathds{1}_{m+h \text{ prime}}.
\end{align*}
This expansion motivates the weight in \eqref{eqn:weightwdefinition}. This is analogous to the sieve weight chosen by OpenAI \cite{openai_positive_2026} in their work on positive proportions of large prime gaps.

\noindent For convenience, for a set $A \subseteq \mathbb{R}$, let $\pi(A)$ denote the number of (integer) primes in $A$. We assume the weights $w$ satisfy the following properties (under \eqref{eqn:elliothalberstam}).
\begin{fact} \label{fact:expectedprimes}
    For each $J \in \{S_1,\ldots,S_{2N}\}$, the interval $m+J \log X$ has the expected prime count, i.e.
    \begin{align*}
        \mathbb{E}_w\left[ \pi(m+J \log X) \right] \approx |J|,
    \end{align*}
    and for any distinct $S,T,U \in \{S_1,\ldots,S_{2N}\}$, we have an upper bound
    \begin{align*}
        \mathbb{E}_w[\pi(m+S \log X)\pi(m+U \log X)\pi(m+T \log X)] \ll {|S| \cdot |T| \cdot |U|}.
    \end{align*}
    Moreover, for $i=0,1$, we amplify the number of primes in $m+A_i \log X$ and upper bound the 2nd-moment, i.e. for $M \ge 10$,
    \begin{align*}
        \mathbb{E}_w\left[ \pi(m+A_i \log X) \right] &\approx M \\
        \mathbb{E}_w\left[ \pi(m+A_i \log X)^2 \right] &\le {2M^2}.
    \end{align*}
\end{fact}
\begin{fact} \label{fact:suppresprimes}
    For $I \in \mathcal{I} \setminus \{A_0,A_1\}$, the weighted mean of $\pi(m+I \log X)$ is small, i.e.
    \begin{align*}
        \mathbb{E}_w \left[\pi(m+I \log X) \right] \approx 0.
    \end{align*}
\end{fact}
\noindent The most interesting property is the following, which we will sketch the proof of later in the section.
\begin{fact}[Alternating Property] \label{fact:alternatingproperty}
    For every $(S,T)=(S_j,S_{j+2})$ or $(S_{2N-1},S_{2N})$, we have
    \begin{align*}
        \mathbb{E}_w\left[ \mathds{1}_{\pi(m+A_0 \log X)=0} \pi(m+S \log X) \right] \text{ small} \implies \mathbb{E}_w\left[ \mathds{1}_{\pi(m+A_0 \log X)>0} \pi(m+T \log X) \right] \text{ small},
    \end{align*}
    and similarly
    \begin{align*}
        \mathbb{E}_w\left[ \mathds{1}_{\pi(m+A_0 \log X)>0} \pi(m+S \log X) \right] \text{ small} \implies \mathbb{E}_w\left[ \mathds{1}_{\pi(m+A_0 \log X)=0} \pi(m+T \log X) \right] \text{ small}.
    \end{align*}
\end{fact}
\begin{rem}
    In reality, we have to discard the $m>2X-(\sup S_{2N}) \log X$ separately, but we ignore this technicality in this section. For simplicity, we also assume Fact \ref{fact:suppresprimes} says $m+I \log X$ does not contain primes.
\end{rem}
\noindent We sketch how Facts \ref{fact:expectedprimes}, \ref{fact:suppresprimes}, \ref{fact:alternatingproperty} allow us to arrive at a contradiction. We will use Fact \ref{fact:alternatingproperty} inductively. We first start from the base case $S_1$ and $S_2$. Note that Fact \ref{fact:expectedprimes} implies
\begin{align} \label{eq:almostsureexactlyonecontainprimes}
    \mathbb{P}_w(\text{exactly one of }m+A_0 \log X \text{ and }m+A_1 \log X \text{ contains primes}) &\approx 1,
\end{align}
which follows from our contradiction assumption and the inequalities
\begin{align*}
    \mathbb{E}_w\left[ \mathds{1}_{\pi(m+A_0 \log X)>0} \right] &\ge \frac{\mathbb{E}_w\left[ \pi(m+A_0 \log X) \right]^2}{\mathbb{E}_w\left[ \pi(m+A_0 \log X)^2 \right]} \ge \frac12,\\
    \mathbb{E}_w\left[ \mathds{1}_{\pi(m+A_0 \log X)>0} \right] &\le 1-\mathbb{P}_w(\pi(m+A_1 \log X)>0) \le \frac12,
\end{align*}
and similarly for $A_1$. Also, it cannot be the case that both $m+A_1 \log X$ and $m+(S_1 \cup S_2) \log X$ contain primes, or else this contradicts our contradiction assumption. Therefore, these two deductions imply
\begin{align*}
        &\mathbb{E}_w\left[ \mathds{1}_{\pi(m+A_0 \log X)=0} \pi(m+S_1 \log X) \right] \text{ small, and}\\
        &\mathbb{E}_w\left[ \mathds{1}_{\pi(m+A_0 \log X)=0} \pi(m+S_2 \log X) \right] \text{ small},
    \end{align*}
For our induction step, we apply Fact \ref{fact:alternatingproperty} along the odd and even chains, i.e. once with $S_1 \to S_3 \to \cdots$ and once with $S_2 \to S_4 \to \cdots$, and the property of whether $\mathds{1}_{\pi(m+A_0 \log X)=0} \pi(m+S_j \log X)$ or $\mathds{1}_{\pi(m+A_0 \log X)=0} \pi(m+S_{j+2} \log X)$ is small alternates.
\begin{center}
    \begin{tikzpicture}[
    x=21mm, y=13mm,
    term/.style={
        node font=\large,
        text height=.7em,
        text depth=.2em,
        inner sep=3pt
    },
    every label/.style={
        node font=\small,
        text depth=.5ex,
        inner sep=1pt
    }
]
    \foreach \row/\first/\second/\third/\last in
        {1/1/3/5/2N-1, 0/2/4/6/2N} {

        \node[term, label=above:{`$=0$' small}]
            (A) at (0,\row) {$S_{\first}$};

        \node[term, label=above:{`$>0$' small}]
            (B) at (1,\row) {$S_{\second}$};

        \node[term, label=above:{`$=0$' small}]
            (C) at (2,\row) {$S_{\third}$};

        \node[term] (D) at (2.8,\row) {$\cdots$};
        \node[term] (E) at (3.8,\row) {$S_{\last}$};

        \draw[-Stealth, semithick]
            (A) edge (B)
            (B) edge (C)
            (C) edge (D)
            (D) edge (E);
    }
\end{tikzpicture}
\end{center}
After arriving at $S_{2N-1}$ and $S_{2N}$, suppose without loss of generality that we have
\begin{align*}
        &\mathbb{E}_w\left[ \mathds{1}_{\pi(m+A_0 \log X)>0} \pi(m+S_{2N-1} \log X) \right] \text{ small, and}\\
        &\mathbb{E}_w\left[ \mathds{1}_{\pi(m+A_0 \log X)>0} \pi(m+S_{2N} \log X) \right] \text{ small},
    \end{align*}
However, we can apply Fact \ref{fact:alternatingproperty} to $S_{2N-1}$ and $S_{2N}$, so we also have
\begin{align*}
    &\mathbb{E}_w\left[ \mathds{1}_{\pi(m+A_0 \log X)=0} \pi(m+S_{2N} \log X) \right] \text{ small}.
\end{align*}
But then these would imply $\mathbb{E}_w[\pi(m+S_{2N} \log X)]$ is small, which contradicts Fact \ref{fact:expectedprimes}!

\noindent We conclude by sketching the proof of Fact \ref{fact:alternatingproperty}. Fact \ref{fact:alternatingproperty} is deduced from the following two properties.
\begin{fact}[Parity of Rough Numbers] \label{fact:parityofroughnumbers}
    Let $S \in \{S_1,\ldots,S_{2N}\}$ and $\xi>0$ be small. Let $\mathcal{B}_i(S)$ be the set of $m$ such that $m+S \log X$ has a rough number with the `wrong' parity, i.e. for some $i=0,1$,
    \begin{align*}
        \mathcal{B}_i(S) := \{m \in (X,2X]:\exists \, h \in \mathbb{Z} \cap S \log X \text{ s.t. }P^-(m+h)>X^\xi, \mu(m+h) \ne 1-2\mathds{1}_{\pi(m+A_i \log X) >0}\}.
    \end{align*}
    Then,
    \begin{align*}
        \mathbb{E}_w\left[ \mathds{1}_{\pi(m+A_i \log X)=0} \pi(m+S \log X) \right] \text{ small} \implies \mathbb{P}_w(m \in \mathcal{B}_i(S)) \text{ small}.
    \end{align*}
\end{fact}
\begin{fact} \label{fact:correlationprimesums}
     Fix $i \in \{0,1\}$. Let $S,T \in \{S_1,\ldots,S_{2N}\}$ be distinct intervals, and recall $\mathcal B_i(S)$ from Fact \ref{fact:parityofroughnumbers}. If $\mathbb{P}_w(m \in \mathcal{B}_i(S))$ is small, then
    \begin{align*}
        \mathbb{E}_w \left[ \pi(m+S \log X) \pi(m+T \log X)\right] \approx {2|S|}\cdot\mathbb{E}_w \left[ \mathds{1}_{\pi(m+A_i \log X)>0} \pi(m+T \log X) \right].
    \end{align*}
\end{fact}
\begin{proof}[Sketch Proof of Fact \ref{fact:alternatingproperty} from Facts \ref{fact:parityofroughnumbers} and \ref{fact:correlationprimesums}]
    First note that $\pi(m+S \log X) \pi(m+T \log X) \le \pi(m+S \log X) \pi(m+U \log X) \pi(m+T \log X)$ by our contradiction assumption (note $\pi(m+S_{2N-1} \log X) \pi(m+S_{2N} \log X)=0$). Suppose for some $i=0,1$,
    \begin{align*}
        \mathbb{E}_w\left[ \mathds{1}_{\pi(m+A_i \log X)=0} \pi(m+S \log X) \right] \text{ small}.
    \end{align*}
    Then by Facts \ref{fact:parityofroughnumbers} and \ref{fact:correlationprimesums}, we have
    \begin{align*}
        {2|S|} \cdot\mathbb{E}_w \left[ \mathds{1}_{\pi(m+A_i \log X)>0} \pi(m+T \log X) \right] &\approx \mathbb{E}_w \left[ \pi(m+S \log X) \pi(m+T \log X)\right]\\
        &\le \mathbb{E}_w \left[ \pi(m+S \log X) \pi(m+T \log X) \pi(m+U\log X)\right]\\
        &\ll |S| \cdot |T| \cdot |U|,
    \end{align*}
    by Fact \ref{fact:expectedprimes}, so we can make $\mathbb{E}_w \left[ \mathds{1}_{\pi(m+A_i \log X)>0} \pi(m+T \log X) \right]$ small by choosing the interval widths appropriately. For the other direction, we may use \eqref{eq:almostsureexactlyonecontainprimes} and $i=1$ of the above.
\end{proof}
\noindent Detailed proofs of Facts \ref{fact:parityofroughnumbers} and \ref{fact:correlationprimesums} can be found in Sections \ref{sec:mobiussign} and \ref{sec:primesumcorrelation} respectively. The phenomenon in Fact \ref{fact:parityofroughnumbers} has an analogue in Bombieri's asymptotic sieve \cite{Bombieri1976Asymptotic}.

\section{Notation}
\noindent
Given a prime $p$, we use $p^+$ to denote the least prime greater than $p$.\\
For $n \ge 2$, put $\rad n:=\prod_{p\mid n}p$.\\
For $n \ge 2$, let $d_k(n)=\#\{(a_1,\ldots,a_k) \in (\mathbb{Z}^+)^k:n=a_1 \cdots a_k\}$.\\
For $x \in \mathbb{R}$, denote $(x)_+ := \max\{x,0\}$.\\
If $A \subseteq \mathbb{R}$ and $X \ge 3$, we use $A \log X$ to denote the set $\{a \log X:a \in A\}$.\\
If $A \subseteq \mathbb{R}$, we use $\sum_{h \in A}$ to denote $\sum_{h \in A \cap \mathbb{Z}}$.\\
We write $\Lambda_{\mathbb{P}}(n):=\mathds{1}_{n \text{ prime}} \log n$, and $\Lambda$ for the von Mangoldt function.\\
%We use $\mathbb{P}$ to denote the set of primes.\\
We use $P^-(n)$ to denote the least prime factor of $n$.\\
For two bounded intervals $S,T \subseteq \mathbb{R}$, we say $S<T$ if $\sup S<\inf T$.\\
Unless explicitly empty, all intervals denoted by $A_0,A_1,S,T,U,I,S_1,\ldots,S_{2N}$ are of the form $(a,b]$, for $b>a \ge 0$.\\
For $b \in \mathbb{Z}^+$, we write $[b] := \{1,2,\ldots,b\}$, and $[0] := \emptyset$.\\
For sets $A,A' \subseteq \mathbb{Z}$, we write $A \triangle A'=(A \setminus A') \cup (A' \setminus A)$.\\
For $X \ge 1$, a set $\mathcal{A} \subseteq \mathbb{Z}$, functions $w,Y:(X,2X] \cap \mathbb{Z} \to \mathbb{R}$ with $w \ge 0$ and $\sum w >0$, we write
\begin{align*}
    \mathbb{E}Y:= \frac1X \sum_{X<m \le 2X} Y(m), \quad \mathbb{E}_wY := \frac{\mathbb{E}[wY]}{\mathbb{E}w}, \quad \mathbb{P}_w(m \in \mathcal{A}) := \mathbb{E}_w\mathds{1}_{\mathcal{A}}.
\end{align*}
\section{Main Propositions and Proof of Theorem \ref{thm:mainthm}}
In this section, we deduce Theorem \ref{thm:mainthm} from four propositions. The first three are proved in Sections \ref{sec:constructionofsieveweights}--\ref{sec:primesumcorrelation}, respectively.

Throughout Propositions \ref{prop:propertiesofsieveweights}--\ref{prop:alternatingproperty}, we assume \eqref{eqn:elliothalberstam} and use the following conventions. Let $\mathcal I$ be a finite collection
of pairwise disjoint bounded intervals with two distinct distinguished intervals $A_0,A_1\in\mathcal I$, and let $M\geq 10$. For an interval $A$ and $m\in(X,2X] \cap \mathbb{Z}$, put
\begin{align*}
    P_A(m):=\frac{1}{\log X}
    \sum_{h\in A\log X}\Lambda_{\mathbb P}(m+h).
\end{align*}
In Propositions \ref{prop:parityroughnumbers}--\ref{prop:alternatingproperty} and their proofs, $K$ denotes an arbitrary function $K:(X,2X] \cap \mathbb{Z}\to\{0,1\}$, which may depend on $X$. All estimates involving $K$ hold uniformly in $K$. The next proposition states that we can define sieve weights with desired properties.
\begin{prop}[Properties of Sieve Weights]\label{prop:propertiesofsieveweights}
    Assume \eqref{eqn:elliothalberstam}. For every choice of $\mathcal I,A_0,A_1$ and $M$ as above,
there exists a family of non-negative weights
$w=w_X:(X,2X] \cap \mathbb{Z}\to\mathbb R$ such that, for $i=0,1$,
    \begin{align}
        \mathbb{E}w=1+o_X(1), &\quad \mathbb{E}w^2 \ll_{\mathcal{I},M} 1, \label{eqn:expectationofw}\\
        \mathbb{E}_w \left[ \frac1MP_{A_i} \right]=1+O(M^{-1}), &\quad
        \mathbb{E}_w \left[ \frac1{M^2}P_{A_i}^2 \right] \le 2+100M^{-1},\label{eqn:expectationofprimesinitial}\\
        \sum_{I \in \mathcal{I} \setminus\{A_0,A_1\}}\mathbb{E}_w P_I \le M^{-1}, &\label{eqn:suppressprimes}
    \end{align}
    for all sufficiently large $X$. Moreover, for fixed $S,T,U$ pairwise disjoint bounded intervals disjoint from every $I \in \mathcal{I}$, put $s=|S|$, $t=|T|$, $u=|U|$. Then,
    \begin{align}
        \mathbb{E}_w P_S =s+o_X(1), \quad
        \mathbb{E}_w P_S^4 \ll_s 1, \quad
        \mathbb{E}_w \left[P_SP_TP_U \right] \le Cstu, \label{eqn:expectationofprimesother}
    \end{align}
    for all sufficiently large $X$, where $C$ is an absolute constant.
\end{prop}
In Propositions \ref{prop:parityroughnumbers}--\ref{prop:alternatingproperty}, $w$ denotes the weight in Section \ref{sec:constructionofsieveweights} in the proof of Proposition \ref{prop:propertiesofsieveweights}.
For each choice of $\mathcal I$, $\{A_0,A_1\}$ and $M$, we fix the parameters and functions defining this weight independently of $S,T,U,\xi$ and $K$.

The following proposition bounds the weighted probability that some rough shift $m+h$ has the `wrong' parity.
\begin{prop}[Parity of Rough Numbers] \label{prop:parityroughnumbers}
    Assume \eqref{eqn:elliothalberstam}. Let $0<\xi<1/100$ and suppose that $M\geq 12\xi^{-1}$.
Define
    \begin{align*}
        D(K) := \mathbb{E}_w\left[ \left( \frac1MP_{A_0}-2K \right)^2+\left( \frac1MP_{A_1}-2(1-K) \right)^2 \right].
    \end{align*}
    For any fixed bounded interval $S$ disjoint from every $I\in\mathcal I$, put $s:=|S|$ and define
\begin{align*}
\mathcal B(S,K,\xi):=
\left\{
m\in(X,2X] \cap \mathbb{Z}:
\begin{array}{l}
\exists\,h\in S\log X\cap\mathbb Z\text{ such that}\\
P^-(m+h)>X^\xi,\quad \mu(m+h)\neq 1-2K(m)
\end{array}
\right\}.
\end{align*}
Then, for all sufficiently large $X$, we have
\begin{align*}
\mathbb P_w(m\in\mathcal B(S,K,\xi))
\ll_{s,\xi}
\mathbb E_w[(1-K)P_S]+D(K)^{1/2}+M^{-1}.
\end{align*}
\end{prop}
\begin{prop}[Correlation of Prime Sums]\label{prop:correlationofprimesums}
    Assume \eqref{eqn:elliothalberstam}. Let $0<\xi<1/100$ and suppose that $M\geq 12\xi^{-1}$. Let $S,T$ be fixed disjoint bounded intervals, each disjoint from every $I\in\mathcal I$, and put $s:=|S|$ and $t:=|T|$. With $\mathcal B(S,K,\xi)$ as in Proposition \ref{prop:parityroughnumbers}, we have, for all sufficiently large $X$,
    \begin{align*}
        \left| \mathbb{E}_w[P_SP_T]-2s\mathbb{E}_w[KP_T] \right| \le C_{s,t} \xi^{1/4}+C_{s,t,\xi} \mathbb{P}_w(m \in \mathcal{B}(S,K,\xi))^{1/2},
    \end{align*}
    where $C_{s,t}$ and $C_{s,t,\xi}$ are constants depending only on $s,t$ and $s,t,\xi$ respectively.
\end{prop}
Combining Propositions \ref{prop:parityroughnumbers} and \ref{prop:correlationofprimesums} gives the following alternating property.
\begin{prop}[Alternating Property]\label{prop:alternatingproperty}
Assume \eqref{eqn:elliothalberstam}. For every $s,t,\varepsilon>0$, there exist constants $\eta=\eta(s,t,\varepsilon)>0$ and $M_0=M_0(s,t,\varepsilon)\geq 10$ such that the following holds for every choice of $\mathcal I,A_0,A_1$ and $M$ as above with $M\geq M_0$.
    
\noindent Let $S<T$ be fixed bounded intervals of lengths $s$ and $t$ respectively, disjoint from every $I \in \mathcal{I}$. Let $U$ be either the empty set or a fixed interval satisfying
    \begin{align*}
        S<U<T, \quad U \cap \bigcup_{I \in \mathcal{I}} I =\emptyset,
    \end{align*}
    and let $u=|U|$ and $P_\emptyset=0$. Define
    \begin{align*}
        \mathcal{E}_{S,T,U} := \left\{ m \in (X,2X] \cap \mathbb{Z}:P_S(m),P_T(m)>0, \, P_U(m)=0 \right\}.
    \end{align*}
    For all sufficiently large $X$, if $D(K) \le \eta^2$ and $\mathbb{P}_w(m \in \mathcal{E}_{S,T,U}) \le \eta^2$, then for each $b \in \{0,1\}$ we have
    \begin{align*}
        \mathbb{E}_w\left[ \mathds{1}_{K=b}P_S \right] \le \eta \implies \mathbb{E}_w\left[ \mathds{1}_{K=1-b}P_T \right] \le Ctu+\e,
    \end{align*}
    where $C$ is the absolute constant from \eqref{eqn:expectationofprimesother}.
\end{prop}
\begin{proof}[Proof of Proposition \ref{prop:alternatingproperty} assuming Propositions \ref{prop:propertiesofsieveweights}, \ref{prop:parityroughnumbers} and \ref{prop:correlationofprimesums}]
    We first consider the case $b=0$, so we wish to prove
    \begin{align*}
        \mathbb{E}_w[(1-K)P_S] \le \eta \implies \mathbb{E}_w[KP_T] \le Ctu+\e.
    \end{align*}
    First note that $P_SP_T \le P_SP_UP_T+\mathds{1}_{\mathcal{E}_{S,T,U}}P_SP_T$, so by Proposition \ref{prop:propertiesofsieveweights} and H\"{o}lder's inequality, we have
    \begin{align*}
        \mathbb{E}_w[P_SP_T] &\le Cstu+\mathbb{E}_w[\mathds{1}_{\mathcal{E}_{S,T,U}}P_SP_T]\\
        &\le Cstu+(\mathbb{E}_wP_S^4)^{1/4}(\mathbb{E}_wP_T^4)^{1/4} \mathbb{P}_w(m \in \mathcal{E}_{S,T,U})^{1/2}\\
        &\le Cstu+C_{s,t}\eta.
    \end{align*}
    Take $0<\xi,\eta<1/100$ for now, and suppose $M \ge 12/\xi$. Proposition \ref{prop:parityroughnumbers} gives
    \begin{align*}
        \mathbb{P}_w(m \in \mathcal{B}(S,K,\xi)) \ll_{s,\xi} \mathbb{E}_w[(1-K)P_S]+D(K)^{1/2}+M^{-1} \ll_{s,\xi} \eta+M^{-1}.
    \end{align*}
    Therefore, using Proposition \ref{prop:correlationofprimesums} and the above, we have
    \begin{align*}
        2s\mathbb{E}_w[KP_T] &\le \mathbb{E}_w[P_SP_T]+C_{s,t} \xi^{1/4}+C_{s,t,\xi} \mathbb{P}_w(m \in \mathcal{B}(S,K,\xi))^{1/2}\\
        &\le Cstu+C_{s,t}\eta+C_{s,t}\xi^{1/4}+C_{s,t,\xi}(\eta^{1/2}+M^{-1/2}).
    \end{align*}
    Choosing $\xi=\xi(s,t,\e)$ then $\eta=\eta(s,t,\e)>0$ sufficiently small, and $M_0(s,t,\e) \ge 12/\xi$ sufficiently large, we are done. For the case $b=1$, we interchange the labels $A_0$ and $A_1$, and replace $K$ by $1-K$, and use the same argument as above.
\end{proof}
We may now prove Theorem \ref{thm:mainthm} using Propositions \ref{prop:propertiesofsieveweights} and \ref{prop:alternatingproperty}.
\begin{proof}[Proof of Theorem \ref{thm:mainthm} assuming Propositions \ref{prop:propertiesofsieveweights} and \ref{prop:alternatingproperty}]
    We may take $X$ integral, since replacing $X$ by $\lfloor X \rfloor$ gives an error of $O(1)$.
    Assume for the sake of contradiction that there exists $\lambda,\delta>0$ and a sequence of integers $X \to \infty$ along which
    \begin{align*}
        \#\left\{X<p \le 2X: \left| \frac{p^+-p}{\log p}-\lambda \right| < \delta \right\}=o\left( \frac{X}{\log X} \right).
    \end{align*}
    In this proof, we restrict $X$ to this sequence. We consider a finite list of fixed disjoint bounded intervals
    \begin{align*}
        A_0,\quad A_1, \quad S_1, \quad S_2, \quad \ldots \quad,S_{2N}
    \end{align*}
    in increasing order defined as follows. Fix an integer $N \ge 2$ such that $\lambda/(2N)<\delta/4$. Set $c=\lambda$. Set the centres of $A_0$ and $A_1$ to be $c $ and $c+\lambda$ respectively, and set the centres of $S_{2i-1},S_{2i}$ to be respectively
    \begin{align*}
        c+(i+1)\lambda-\frac{i \lambda}{2N}, \qquad c+(i+1)\lambda+\frac{i\lambda}{2N} \quad (1 \le i \le N).
    \end{align*}
    We require the widths of these intervals to be less than $\min\{\delta/4,\lambda/(4N)\}$. Observe that
    \begin{align} \label{eqn:distanceproperty}
        |y-x-\lambda|<\delta/2 \qquad \text{ for all } x \in S, \ y \in T
    \end{align}
    holds for each of the pairs $(S,T)$ amongst
    \begin{align*}
        (A_0,A_1), \quad (A_1,S_1), \quad (A_1,S_2), \quad (S_{2N-1},S_{2N}), \quad (S_j,S_{j+2})  \quad 1 \le j \le 2N-2.
    \end{align*}
    To apply Proposition \ref{prop:alternatingproperty} inductively, we impose the following requirements on the widths of the intervals. Let $s_j=|S_j|$. First fix $s_{2N}<\min\{\delta/4,\lambda/(4N)\}$ and set $\eta_{2N} := s_{2N}/4$. For $j=2N-1,\ldots,1$, we choose $s_j>0$ such that
    \begin{align*}
        Cs_js_{j+1} \le \frac{\eta_{j+1}}{2},
    \end{align*}
    where $C$ is the absolute constant in \eqref{eqn:expectationofprimesother}. Having chosen $s_j$, set
    \begin{align*}
        \eta_j=\begin{cases}
            \eta(s_j,s_{2N},s_{2N}/4), &\quad j=2N-1,\\
            \eta(s_j,s_{j+2},\eta_{j+2}/2), &\quad 1 \le j \le 2N-2.
        \end{cases}
    \end{align*}
    We will take $M$ to be sufficiently large in terms of all of them, and $X$ to be sufficiently large along the sequence.
    Define $\mathcal{I}$ to be $A_0,A_1$ and all the intervening intervals between successive intervals above, i.e.
    \begin{align*}
        \mathcal{I} := \Big\{ A_0, A_1,(\sup A_0,\inf A_1],(\sup A_1,\inf S_1],(\sup S_1,\inf S_2],\ldots,(\sup S_{2N-1},\inf S_{2N}] \Big\}.
    \end{align*}
    Let $w$ be the weight supplied by Proposition \ref{prop:propertiesofsieveweights}. We now check the conditions of Proposition \ref{prop:alternatingproperty}. Let $\mathcal{A}$ be the set of integers $m \in (X,2X]$ satisfying at least one of the following:
    \begin{enumerate}[(i)]
        \item There is a prime in the set $m +I\log X$ for some $I \in \mathcal{I} \setminus \{A_0,A_1\}$.
        \item There are consecutive primes $p,p^+$ between $\inf \left\{ m+A_0 \log X \right\}$ and $\sup \left\{ m+S_{2N} \log X \right\}$ satisfying
        \begin{align*}
            \left| \frac{p^+-p}{\log X}-\lambda \right|<\frac{\delta}{2}.
        \end{align*}
    \end{enumerate}
    We now upper bound $\mathbb{P}_w(m \in \mathcal{A})$. Note that by \eqref{eqn:suppressprimes}, $\mathbb{P}_w((\mathrm i)) \le M^{-1}$. Write the interval in (ii) as $[m+a \log X,m+b \log X]$. Then,
    \begin{align*}
        \sum_{\substack{X<m \le 2X\\ \text{(ii) holds}}} 1 \le \sum_{X<m \le 2X} \sum_{\substack{m+a \log X \le p \le m+b \log X\\ |\frac{p^+-p}{\log X}-\lambda|<\frac{\delta}{2}}} 1 \le \sum_{\substack{X<p \le 2X+b \log X\\ |\frac{p^+-p}{\log X}-\lambda|<\frac{\delta}{2}}} \sum_{p-b\log X \le m \le p-a \log X} 1 = o(X)+O((\log X)^2),
    \end{align*}
    using $\log p/\log X=1+O((\log X)^{-1})$ and our assumption. Therefore by Cauchy--Schwarz,
    \begin{align*}
        \mathbb{P}_w((\mathrm{ii}))= \frac{\mathbb{E}[w\mathds{1}_{(\mathrm{ii})}]}{\mathbb{E}w} \le \frac{(\mathbb{E}w^2)^{1/2}}{\mathbb{E}w} \mathbb{E}(\mathds{1}_{(\mathrm{ii})})^{1/2} \le \frac1M
    \end{align*}
    for $X$ sufficiently large in terms of $M$. Therefore, $\mathbb{P}_w(m \in \mathcal{A}) \le 2M^{-1}$. Thus, for $S<T$ intervals of the list $S_1,\ldots,S_{2N}$ satisfying \eqref{eqn:distanceproperty} with at most one other member $U$ of the list between them, we have $\mathbb{P}_w(m \in \mathcal{E}_{S,T,U}) \le 2M^{-1} \le \eta^2$.

    We now check the condition on $D(K)$. Put $J_i=\mathds{1}_{P_{A_i}>0}$ for $i=0,1$. Observe that if $J_0=J_1=1$ and (i) does not hold, then the largest prime in $m+A_0 \log X$ and the least prime in $m+A_1 \log X$ are consecutive, so (ii) holds, so $\mathbb{P}_w(J_0=J_1=1) \le 2M^{-1}$. Moreover, by \eqref{eqn:expectationofprimesinitial} and Cauchy--Schwarz, we have
    \begin{align*}
        \mathbb{E}_wJ_i \ge \frac{(\mathbb{E}_w P_{A_i}/M)^2}{\mathbb{E}_w(P_{A_i}/M)^2}\ge \frac12-O(M^{-1}).
    \end{align*}
    Also, note that
    \begin{align*}
        \mathbb{E}_w J_i=\mathbb{P}_w(J_i=1) \le \mathbb{P}_w(J_0=J_1=1)+1-\mathbb{P}_w(J_{1-i}=1) \le \frac12+O(M^{-1}),
    \end{align*}
    so $\mathbb{E}_w J_i=1/2+O(M^{-1})$. Moreover, by inclusion--exclusion we have
    \begin{align*}
        \mathbb{P}_w(J_0=J_1=0)=1-\mathbb{P}_w(J_0=1)-\mathbb{P}_w(J_1=1)+\mathbb{P}_w(J_1=J_0=1) \ll M^{-1},
    \end{align*}
    so $\mathbb{P}_w(J_0=J_1)\ll M^{-1}$. Using $P_{A_i}J_i=P_{A_i}$, we have
    \begin{align*}
        \mathbb{E}_w\left[\left(\frac{P_{A_i}}{M}-2J_i\right)^2\right] = \frac{1}{M^2}\mathbb{E}_wP_{A_i}^2-\frac{4}{M}\mathbb{E}_wP_{A_i} +4\mathbb{E}_wJ_i \ll M^{-1},
    \end{align*}
    so $D(J_0) \ll M^{-1}$ since $\mathbb{P}_w(J_0+J_1=1) \ge 1-O(M^{-1})$.

    Therefore, if $S<T$ are members of the list $S_1,\ldots,S_{2N}$ satisfying \eqref{eqn:distanceproperty} with at most one other member $U$ of the list between them, then for $b \in \{0,1\}$, we have by Proposition \ref{prop:alternatingproperty},
    \begin{align} \label{eqn:applyingalternatingprop}
        \mathbb{E}_w[\mathds{1}_{J_0=b}P_S] \le \eta \implies \mathbb{E}_w[\mathds{1}_{J_0=1-b}P_T] \le Ctu+\e,
    \end{align}
    where $t=|T|$ and $u=|U|$. We now wish to apply this inductively. Put $K_{2i-1}=K_{2i}=J_0$ for odd $i$, and $K_{2i-1}=K_{2i}=1-J_0$ for even $i$. We will show by induction that
    \begin{align} \label{eqn:alternatingpropertyafterinduction}
        \mathbb{E}_w[(1-K_j)P_{S_j}] \le \eta_j \quad (1 \le j \le 2N).
    \end{align}
    \textbf{Base case.} For $j=1,2$, outside $\mathcal{A}$ we have $J_1P_{S_1}=J_1P_{S_2}=0$. Using $\mathbb{P}_w(J_0=J_1) \ll M^{-1}$ and Cauchy--Schwarz, we get
    \begin{align*}
        \mathbb{E}_w[(1-J_0)P_{S_j}] &\le \mathbb{E}_w[J_1P_{S_j}\mathds{1}_{J_0 \neq J_1}]+\mathbb{E}_w[(1-J_0)P_{S_j}\mathds{1}_{J_0 =J_1}]\\
        &\le \mathbb{E}_w[J_1P_{S_j} \mathds{1}_{\mathcal{A}}]+\mathbb{E}_w[(1-J_0)P_{S_j}\mathds{1}_{J_0 =J_1}]\\
        &\le \mathbb{E}_w[P_{S_j}^4]^{1/4}(\mathbb{P}_w(m \in \mathcal{A})^{1/2}+\mathbb{P}_w(J_0=J_1)^{1/2})\\
        &\ll_{s_j} M^{-1/2},
    \end{align*}
    and we can take $M$ sufficiently large.

    \noindent \textbf{Inductive step.} For $1 \le j \le 2N-2$, if \eqref{eqn:alternatingpropertyafterinduction} holds for $j$, then using $K_{j+2}=1-K_{j}$ we have
    \begin{align*}
        \mathbb{E}_w[(1-K_{j+2})P_{S_{j+2}}] \le Cs_{j+1}s_{j+2}+\eta_{j+2}/2 \le \eta_{j+2},
    \end{align*}
    which proves \eqref{eqn:alternatingpropertyafterinduction} by induction, so we have
    \begin{align*}
        \mathbb{E}_w[(1-K_{2N})P_{S_{2N}}] \le \eta_{2N}.
    \end{align*}
    On the other hand, applying \eqref{eqn:applyingalternatingprop} to $S_{2N-1},S_{2N}$ with $u=0$ and using $K_{2N-1}=K_{2N}$, we have
    \begin{align*}
        \mathbb{E}_wP_{S_{2N}} = \mathbb{E}_w[K_{{2N}}P_{S_{2N}}]+\mathbb{E}_w[(1-K_{2N})P_{S_{2N}}] \le \frac{s_{2N}}{4}+\eta_{2N} = \frac{s_{2N}}{2},
    \end{align*}
    which contradicts \eqref{eqn:expectationofprimesother} for all sufficiently large $X$, and we are done.
\end{proof}

\subsection{What happens unconditionally?}
\label{subsec:unconditionalinvestigation} In this subsection, we investigate how our strategy fails if we do not assume \eqref{eqn:elliothalberstam}. For $0<\sigma\leq 1$, write $(\mathrm{EH}_\sigma)$ for the statement that,
for every fixed $0<\theta<\sigma$ and $A>0$,
\begin{align*} \label{eqn:levelofdistributionsigma}
 \sum_{q\leq X^\theta}\mu^2(q)
 \max_{\substack{a\pmod q\\(a,q)=1}}
 \left|
   \sum_{\substack{X<n\leq 2X\\n\equiv a\pmod q}}
      \Lambda_{\mathbb P}(n)-\frac{X}{\varphi(q)}
 \right|
 \ll_{\theta,A}\frac{X}{(\log X)^A}.
 \tag{$\mathrm{EH}_\sigma$}
\end{align*}
Therefore, $(\mathrm{EH}_1)$ is \eqref{eqn:elliothalberstam}, while $(\mathrm{EH}_{1/2})$ follows from the Bombieri--Vinogradov theorem. We state (without proof) unconditional analogous of Propositions \ref{prop:propertiesofsieveweights}, \ref{prop:parityroughnumbers}, and \ref{prop:correlationofprimesums}.
\begin{prop}[Properties of Sieve Weights at Level $\sigma$]
\label{prop:lowerlevelinput}
Assume \eqref{eqn:levelofdistributionsigma}. With the conventions of Proposition \ref{prop:propertiesofsieveweights},
and for $M$ sufficiently large in terms of $\sigma$, there are non-negative weights $w$ for which \eqref{eqn:expectationofw}, \eqref{eqn:suppressprimes}, and \eqref{eqn:expectationofprimesother} hold, with the implied constant in $\mathbb E w^2\ll 1$ also allowed to depend on $\sigma$. Instead of \eqref{eqn:expectationofprimesinitial}, we have, for $i=0,1$,
\begin{equation}
 \mathbb E_w\left[\frac{P_{A_i}}{M}\right]
       =1+O_\sigma(M^{-1}),
 \qquad
 \mathbb E_w\left[\left(\frac{P_{A_i}}{M}\right)^2\right]
       \leq \frac{2}{\sigma}+O_\sigma(M^{-1}),
 \label{eq:lowerlevelmoments}
\end{equation}
for all sufficiently large $X$.
\end{prop}

Even if we had unconditional Propositions \ref{prop:parityroughnumbers} and \ref{prop:correlationofprimesums}, our earlier proof of Theorem \ref{thm:mainthm} still would not work. Let $Y_i:=P_{A_i}/M$ and $J_i:=1_{P_{A_i}>0}$. Under the contradiction assumption in the proof of Theorem \ref{thm:mainthm}, we still have $\mathbb P_w(J_0=J_1=1)\ll M^{-1}$. However, \eqref{eq:lowerlevelmoments} and Cauchy--Schwarz only give
\begin{align*}
 \mathbb P_w(J_i=1)
   \geq\frac{(\mathbb E_wY_i)^2}{\mathbb E_wY_i^2}
   \geq\frac{\sigma}{2}-O_\sigma(M^{-1}),
 \qquad
 \mathbb P_w(J_0=J_1=0)
   \leq 1-\sigma+O_\sigma(M^{-1}).
\end{align*}
In particular, it does not follow that almost exactly one of $m+A_0 \log X$ and $m+A_1 \log X$ contains primes. Expanding the definition of $D(J_0)$ in Proposition \ref{prop:parityroughnumbers}, we only have
\begin{equation}
 D(J_0)\leq 4(\sigma^{-1}-1)+O_\sigma(M^{-1/2}).
 \label{eq:lower-level-defect}
\end{equation}
At a fixed $\sigma<1$, increasing $M$ does not make $D(J_0)$ tend to zero. In reality, if we use \eqref{eqn:levelofdistributionsigma} instead of \eqref{eqn:elliothalberstam}, we have weaker consequences of Propositions \ref{prop:parityroughnumbers} and \ref{prop:correlationofprimesums}.

\begin{prop}[Parity of Rough Numbers at Level $\sigma$]
\label{prop:parityLD}
Assume \eqref{eqn:levelofdistributionsigma}, where $1/2\leq\sigma\leq1$. Let $0<\xi<1/100$ and suppose that $M\geq12\xi^{-1}$. Let $S$ be a fixed bounded interval disjoint from every
$I\in\mathcal I$, and put $s:=|S|$. Then, for all sufficiently large $X$,
\begin{align*}
\mathbb P_w\left(m\in \mathcal B(S,K,\xi)\right)
\ll_{s,\xi}
\mathbb E_w\bigl[(1-K)P_S\bigr]
+D(K)^{1/2}
+M^{-1}
+\frac{1-\sigma}{\xi}.
\end{align*}
The implied constant depends only on $s$ and $\xi$.
\end{prop}
\begin{prop}[Correlation of Prime Sums at Level $\sigma$]
\label{prop:correlationLD}
Assume \eqref{eqn:levelofdistributionsigma}, where $1/2\leq\sigma\leq1$. Let $0<\xi<1/100$ and suppose that $M\geq12\xi^{-1}$. Let $S,T$ be fixed disjoint bounded intervals, each disjoint from every $I\in\mathcal I$, and put $s:=|S|$ and $t:=|T|$. Then, for all sufficiently large $X$,
\begin{align*}
\left|
    \mathbb E_w[P_SP_T]
    -2s\,\mathbb E_w[KP_T]
\right|
\leq{}&
C_{s,t}\left(\xi^{1/4}+(1-\sigma)^{1/2}\right)
+
C_{s,t,\xi}
\mathbb P_w(m\in \mathcal B(S,K,\xi))^{1/2},
\end{align*}
where $C_{s,t}$ and $C_{s,t,\xi}$ depend only on $s,t$ and $s,t,\xi$ respectively.
\end{prop}
We see that if $\sigma < 1$, then the above errors are fixed, so the analogous arguments will not work. Therefore, new arguments are necessary to prove Theorem \ref{thm:mainthm} unconditionally.

\section{Construction of Sieve Weights} \label{sec:constructionofsieveweights}
In this section, we construct the sieve weight $w$ and prove Proposition \ref{prop:propertiesofsieveweights}. Let $\mathcal{I}$ be a finite collection of pairwise disjoint bounded intervals with two distinguished intervals $A_0,A_1$, and fix $M \ge 10$. Choose numbers $\tau_I>0$ with $\sum_{I \in \mathcal{I}} \tau_I \le M^{-2}$. For each $I \in \mathcal{I}$, let $f_{I,0} \in \mathbb{R}$, and for $j \ge 1$ let $f_{I,j}$ be real-valued symmetric smooth functions with
\begin{align*}
    \operatorname{supp}f_{I,j} \subseteq \left\{ (u_1,\ldots,u_j) \in \mathbb{R}_{>0}^j:u_1+\cdots+u_{j}<\tau_I \right\},
\end{align*}
and suppose that only finitely many of the functions are non-zero. Put
\begin{align*}
    F_{I,j}(\mathbf x)=\int_{u_i \ge x_i \, (1 \le i \le j)} f_{I,j}(\mathbf u) \d \mathbf{u}, \qquad F_{I,0} := f_{I,0}.
\end{align*}
For a finite set $B \subseteq \mathbb{Z}$ and a symmetric function $F$ of $|B|$ variables, we let
\begin{align*}
    \lambda_F(m;B) := \sum_{\substack{d_h \mid m+h\\ h \in B}} \prod_{h \in B} \mu(d_h) \cdot F \left( \left( \frac{\log d_h}{\log X} \right)_{h \in B} \right),
\end{align*}
and for $B=\emptyset$, $\lambda_F(m;B)=F$. We use the multi-dimensional sieve of Maynard \cite{maynard_small_2015}, following the construction of \cite[Sections 3--5]{openai_positive_2026}. We define the weight $w$ by
\begin{align} \label{eqn:weightwdefinition}
    w(m) := \prod_{I \in \mathcal{I}} \left( \sum_{j \ge 0} \sum_{\substack{B \subseteq I \log X \cap \mathbb{Z}\\|B|=j}} \lambda_{F_{I,j}}(m;B) \right)^2.
\end{align}
Here, $f_{I,j}$ may depend on $M$ and $\mathcal{I}$, and we will choose $f_{I,j}$ later in the section.\\
We deduce a weighted form of \eqref{eqn:elliothalberstam} more convenient for our applications.
\begin{lem}\label{lem:equivalentEH}
    Assume \eqref{eqn:elliothalberstam}. For every fixed $0<\sigma<1$, $A>0$, $B\ge1$, and $C>0$, we have
\begin{align} \label{eqn:equivalentEH}
\sum_{q\le X^\sigma}\mu^2(q)B^{\omega(q)}
\sup_{\substack{u\in\mathbb R\\ |u|\le C\log X}}
\max_{\substack{a\Mod q\\ (a,q)=1}}
\left|
\sum_{\substack{X+u<n\le 2X+u\\n\equiv a\pmod q}}
\Lambda_{\mathbb{P}}(n)
-\frac{X}{\varphi(q)}
\right| \ll_{\sigma,A,B,C}\frac{X}{(\log X)^A}
\end{align}
as $X \to \infty$
\end{lem}
\begin{proof}
    We first ignore the supremum over $u$. Let
    \begin{align*}
        E_q := \max_{\substack{a\Mod q\\ (a,q)=1}}
\left|
\sum_{\substack{X<n\le 2X\\n\equiv a\pmod q}}
\Lambda_{\mathbb{P}}(n)
-\frac{X}{\varphi(q)}
\right|.
    \end{align*}
    Trivially, we have $E_q \ll X \log X/\varphi(q)$, and note
\begin{align*}
\sum_{q\le X^\sigma}\mu^2(q)B^{2\omega(q)}E_q
&\ll X\log X\sum_{q\le X^\sigma}
\frac{\mu^2(q)B^{2\omega(q)}}{\varphi(q)}\\
&\le X\log X\prod_{p\le X^\sigma}\left(1+\frac{B^2}{p-1}\right)\\
&\ll_B X(\log X)^{B^2+1}.
\end{align*}
Using Cauchy--Schwarz and \eqref{eqn:elliothalberstam}, we have for each fixed $D>0$,
\begin{align*}
\left(\sum_{q\le X^\sigma}\mu^2(q)B^{\omega(q)}E_q\right)^2
&\le
\left(\sum_{q\le X^\sigma}\mu^2(q)E_q\right)
\left(\sum_{q\le X^\sigma}\mu^2(q)B^{2\omega(q)}E_q\right)
\ll_{\sigma,D,B}
\frac{X}{(\log X)^D}\cdot X(\log X)^{B^2+1},
\end{align*}
and we take $D=2A+B^2+1$. Now we consider the supremum over $u$. For $|u| \le C\log X$, note that
\begin{align*}
\left|
\sum_{\substack{X+u<n\le2X+u\\n\equiv a\Mod q}}\Lambda_{\mathbb{P}}(n)
-
\sum_{\substack{X<n\le2X\\n\equiv a\Mod q}}\Lambda_{\mathbb{P}}(n)
\right|
\ll_C (\log X)^2.
\end{align*}
Therefore, the left-hand side of \eqref{eqn:equivalentEH} is
\begin{align*}
\sum_{q\le X^\sigma}\mu^2(q)B^{\omega(q)}E_q
+O_{B,C}\left(X^\sigma (\log X)^{B+2}\right),
\end{align*}
and we are done using the above estimates.
\end{proof}
We introduce some notation. For a finite set $\mathcal{H}$ of integers, put
\begin{align*}
    \mathfrak{S}(\mathcal{H}):=\prod_{p} \left( 1-\frac{\#(\mathcal{H} \mod p)}{p} \right) \left( 1-\frac1p \right)^{-|\mathcal{H}|}.
\end{align*}
For a smooth function $F$ of $j$ variables, put $\partial F := (-1)^j \partial_1 \cdots \partial_j F$, and when $j=0$ this denotes the scalar $F$ itself.

The next lemma provides us with all the sieve calculations we need in the paper. On a first reading, take $d=1$, $B_1=\{h_1\}$, $B_2=\{h_2\}$, $\mathcal{H}=B$, $L_{h,1}=\log X$, $r=0$, and $k=2$.
\begin{lem}[Sums of Products of Divisor Sums]\label{lem:sieveproducts}
Let $B_1,\ldots,B_k$ be finite sets of integers $|h|\le C\log X$, with $C,k$, and $|B_1|,\ldots,|B_k|$ fixed. Put
$B=\bigcup_i B_i$. We take either $\mathcal H=B$, or $\mathcal H=B\cup\{h_0\}$ with $h_0\notin B$ and $|h_0|\le C\log X$. In the latter case assume \eqref{eqn:elliothalberstam}.

For $\mathcal{H} \ne \emptyset$ fix $a \in \mathcal{H}$. Fix an integer $K$ and let $\mathcal{D}=\mathcal{D}(X)$ be the set of positive and squarefree integers $d$ with $\omega(d)\le K$ and satisfies \eqref{eqn:masterlemmasupportcondition}. Put $d_0=d$ if $\mathcal{H}=B \cup \{h_0\}$ and $a=h_0$, and put
$d_0=1$ otherwise. Write
\begin{align*}
 \chi_d(m)=\mathds{1}_{d \mid m+a}
 \begin{cases}
  1,&\mathcal H=B,\\
  \Lambda_{\mathbb{P}}((m+h_0)/d_0),&\mathcal H=B\cup\{h_0\},
 \end{cases}
 \qquad \rho_d=\frac{1}{d_0\varphi(d/d_0)} .
\end{align*}
Let $\mathfrak S_d(\mathcal H)$ be the singular series $\mathfrak S(\mathcal H)$ with the factor at each $p\mid d$ replaced by
\begin{align*}
 \left(1-\frac1p\right)^{1-|\mathcal H|}
 \mathbf 1_{h\not\equiv a\Mod p\ \mathrm{for\ all}\ h\in\mathcal H\setminus\{a\}} .
\end{align*}
We allow $k=0$ with the usual conventions. If $\mathcal H=\varnothing$, omit $a$ and take $\mathcal{D}=\{1\}$,  $d_0=1$, $\chi_1\equiv1$. For $d \in \mathcal{D}$ and $h\in B$ choose $(\log X)^{1/3}\le L_{h,d}\le \log X$. For each $i$, let $F_i$ range over a family of symmetric functions on $\mathbb R_{\ge0}^{B_i}$ admitting smooth extensions to $\mathbb R^{B_i}$ supported in a fixed compact set and derivatives uniformly bounded. Put
\begin{align*}
 \lambda_i(m)=
 \sum_{\substack{e_h\mid m+h\ \forall h\in B_i\\
                 (e_a,d)=1\ \mathrm{if}\ a\in B_i}}
 \left(\prod_{h\in B_i}\mu(e_h)\right)
 F_i\left(\left(\frac{\log e_h}{L_{h,d}}\right)_{h\in B_i}\right).
\end{align*}
Let $w_{\mathcal H}$ denote the weight in \eqref{eqn:weightwdefinition} with the sets in each sum to be disjoint from $\mathcal H$, i.e.
\begin{align*}
    w_{\mathcal H}(m) := \prod_{I \in \mathcal{I}} \Bigg( \sum_{j \ge 0} \sum_{\substack{A \subseteq I \log X \cap \mathbb{Z}\\|A|=j\\ A \cap \mathcal{H} =\emptyset}} \lambda_{F_{I,j}}(m;A) \Bigg)^2.
\end{align*}
For $r\in\{0,1,2\}$, suppose that there is a fixed $\eta>0$ such that for every $d\in\mathcal D$ there are $\sigma_{i,d}\ge 0$
satisfying
\begin{align}
 \operatorname{supp}F_i\subseteq
 \Bigg\{\mathbf x\ge0:\sum_{h\in B_i}L_{h,d} x_h &\le \sigma_{i,d} \log X\Bigg\}, \notag\\
 \frac{\log d}{\log X}+\sum_i\sigma_{i,d}+2r\sum_{I\in\mathcal I}\tau_I &\le 1-\eta. \label{eqn:masterlemmasupportcondition}
\end{align}
Then there exist remainders $R_d$ with $\sum_{d \in \mathcal{D}} |R_d| \ll_A (\log X)^{-A}$ for every fixed $A>0$ such that
\begin{align}\label{eq:sieveproducts}
 \mathbb E\left[w_{\mathcal H}^r\chi_d\prod_{i=1}^k\lambda_i\right]
 =\frac{\rho_d}{\prod_{h\in B}L_{h,d}}
 \left(\mathfrak S_d(\mathcal H)c_r(w)\mathcal C
       +O\left((\log X)^{-1/6}(\log \log X)^{O(1)}\right)\right)+R_d ,
\end{align}
where $c_r(w)=\lim_{X\to\infty}\mathbb E w^r$ exists and
\begin{align*}
 c_0(w)=1,\qquad
 c_1(w)=\prod_{I\in\mathcal I}\sum_{j\ge0}
                \frac{|I|^j}{j!}\|f_{I,j}\|_2^2 .
\end{align*}
The constant $\mathcal C$ depends only on the functions $F_1,\ldots,F_k$ and the cardinalities
\begin{align*}
\left|\bigcap_{i\in J}B_i\right|,
\qquad \varnothing\ne J\subseteq\{1,\ldots,k\}.
\end{align*}
If $B_{i_1} \cap B_{i_2} \cap B_{i_3} =\emptyset$ for all pairwise distinct $i_1,i_2,i_3$, then
\begin{align}\label{eq:sievederivatives}
 \mathcal C=\int_{[0,\infty)^{|B'|}}\prod_{i=1}^k\partial F_i((y_h)_{h\in B_i})
                         \prod_{h\in B'}\mathrm dy_h,
 \qquad B'=\{h\in B:\#\{i:h\in B_i\}=2\},
\end{align}
with $y_h=0$ for $h\notin B'$. Moreover, $R_d=0$ except when
\begin{align*}
\chi_d(m)=\mathbf 1_{d\mid m+a}\Lambda_{\mathbb{P}}(m+h_0),
\qquad d>1,\quad h_0\ne a.
\end{align*}
The implied constants depend only on $C,k, (|B_i|)_i,K,\eta,w$, the support and derivative bounds for the extensions of $F_i$.
\end{lem}

\begin{proof}
We first take $r=0$. Write $\delta=|\mathcal H|-|B|$ and index the divisor variables by $\Gamma=\{(i,h):1\le i\le k,\ h\in B_i\}$. Let $\Gamma_h$ consist of the pairs in $\Gamma$ with second coordinate $h$. Expanding the left-hand side of \eqref{eq:sieveproducts} and interchanging the order of summation gives
\begin{align} \label{eqn:masterlemmaproofexpanded}
     \sum_{\substack{\mathbf e\\ (e_{(i,a)},d)=1\, \forall i}}
 \left(\prod_{\gamma\in\Gamma}\mu(e_\gamma)\right)
 \prod_i F_i\left(\left(\frac{\log e_{(i,h)}}{L_{h,d}}\right)_{h\in B_i}\right)
 \mathbb E\left[\chi_d(m)
        \prod_{(i,h)\in\Gamma}\mathbf 1_{e_{(i,h)}\mid m+h}\right].
\end{align}
The support condition of $F_i$ gives $d\prod_\gamma e_\gamma\le X^{1-\eta}$, and we only need to consider squarefree divisors. Let
\begin{align*}
    q=\frac{\operatorname{lcm}_{\gamma \in \Gamma} e_\gamma}{(\operatorname{lcm}_{\gamma \in \Gamma} e_\gamma,d)}.
\end{align*}
Since $\operatorname{lcm}_{\gamma \in \Gamma} e_\gamma$ is squarefree, we have $(q,d)=1$. Define
\begin{align*}
    \mathcal{H}_p:= \{h \in B:p \mid e_{(i,h)} \text{ for some } i \text{ with }h \in B_i\}.
\end{align*}
The system of congruences $m \equiv -a \Mod{d}$, $m \equiv -h \Mod{e_{(i,h)}} \, \forall (i,h) \in \Gamma$ is solvable if and only if
\begin{align*}
    \#(\mathcal{H}_p \mod p)=1 &\quad \forall p \mid q,\\
    h \equiv a \Mod{p} &\quad \forall p \mid d, h \in \mathcal{H}_p.
\end{align*}
Moreover, note that $a \notin \mathcal{H}_p$ for any $p \mid d$ by $(e_{(i,a)},d)=1$. If either of the above conditions fails, the inner expectation vanishes, and otherwise the solutions form a single residue class $m \Mod{dq}$.

If $\delta=0$, we have $\chi_d(m)=\mathds{1}_{d \mid m+a}$ so the expectation in \eqref{eqn:masterlemmaproofexpanded} is $1/(dq)+O(1/X)$. Using the support condition of $F_i$, the outer sum contains $O((X^{1-\eta}/d)(\log X)^{O(1)})$ tuples. Therefore, the total error is $O(d^{-1}X^{-\eta}(\log X)^{O(1)})$.

If $\delta=1$, in the inner expectation of \eqref{eqn:masterlemmaproofexpanded} we change our variables from $m$ to $n := (m+h_0)/d_0$, and let $Y=X/d_0$. The residue class $m \Mod{dq}$ descends to a residue class $n\equiv b \Mod{dq/d_0}$, and note
\begin{align*}
    \frac{dq}{d_0} \le \frac{X^{1-\eta}}{d_0} \le Y^{1-\eta}, \qquad Y+\frac{h_0}{{d_0}}<n \le 2Y+\frac{h_0}{d_0}.
\end{align*}
In particular, $n>dq/d_0$, so if $(b,dq/d_0)>1$ then $n$ would be composite so $\Lambda_{\mathbb{P}}(n)=0$. Thus we may assume $(b,dq/d_0)=1$. The following observation will be useful later.
\begin{itemize}
    \item For $p \mid q$ and $h \in \mathcal{H}_p$, $-m \equiv h \Mod{p}$ but we are restricting to $\Lambda_{\mathbb{P}}((m+h_0)/d_0) \ne 0$, so we must have $h \not \equiv h_0 \Mod{p}$ since $(q,d)=1$.
    \item For $p \mid d/d_0$, similarly we have $a \not \equiv h_0 \Mod{p}$.
\end{itemize}
Therefore, the inner expectation of \eqref{eqn:masterlemmaproofexpanded} is
\begin{align*}
    \frac1X\sum_{\substack{Y+h_0/d_0<n\le 2Y+h_0/d_0\\n\equiv b\Mod {dq/d_0}}}
    \Lambda_{\mathbb{P}}(n)
 =:\frac1{d_0\varphi(dq/d_0)}+E(\mathbf e,d).
\end{align*}
We now sum $E(\mathbf{e},d)$ over $\mathbf{e}$ and $d \in \mathcal{D}$. We first fix $d_0$. Let $Q=dq/d_0$ and we want to upper bound the number of tuples $(d,\mathbf{e})$ giving rise to $Q$. Note each $e_\gamma$ divides $d_0Q$, so the number of choices of $\mathbf{e}$ is
\begin{align*}
    \le \tau(d_0Q)^{|\Gamma|}\le 2^{|\Gamma|(\omega(d_0)+\omega(Q))}\le 2^{K|\Gamma|} 2^{\omega(Q)|\Gamma|},
\end{align*}
since $Q$ is squarefree and $(d_0,Q)=1$. Also, since $d/d_0 \mid Q$, the number of choices for $d/d_0$ is at most $\tau(Q) = 2^{\omega(Q)}$. Therefore,
\begin{align*}
    \#\{(d,\mathbf{e}) \text{ giving rise to }Q\} \le 2^{K|\Gamma|} (2^{|\Gamma|+1})^{\omega(Q)}.
\end{align*}
Therefore, noting that $Q \le Y^{1-\eta}$, by Lemma \ref{lem:equivalentEH} we have
\begin{align*}
    \sum_{\substack{d,\mathbf{e}\\d \in \mathcal{D}\\d_0 \text{ fixed}}} |E(\mathbf{e},d)| &\le \frac{2^{K|\Gamma|}}{X} \sum_{Q \le Y^{1-\eta}} \mu(Q)^2(2^{|\Gamma|+1})^{\omega(Q)} \max_{\substack{b \Mod{Q}\\(b,Q)=1}} \Bigg| \sum_{\substack{Y+h_0/d_0<n \le 2Y+h_0/d_0\\n \equiv b \Mod{Q}}} \Lambda_{\mathbb{P}}(n)-\frac{Y}{\varphi(Q)} \Bigg|\\
    &\ll_{A,|\Gamma|,K} \frac{1}{d_0(\log X)^A}.
\end{align*}
For $d_0=d$, this error is absorbed into the parenthesis in \eqref{eq:sieveproducts}. Otherwise, $d_0=1$ and since $d$ is already being summed over, we have the required upper bound for $\sum_{d \in \mathcal{D}} |R_d|$.

We now sum the main terms. Call $\mathbf e$ compatible if every $e_\gamma$ is squarefree, $(e_{(i,a)},d)=1$ whenever $a\in B_i$, and the system of congruences following \eqref{eqn:masterlemmaproofexpanded} is solvable. When $\delta=1$
we also require $(b,dq/d_0)=1$.

Choose a smooth compactly supported extension $\widetilde F_i$ of $F_i$ to $\mathbb R^{B_i}$. For $\mathbf x\ge 0$, Fourier inversion applied to $\exp(\sum_{h\in B_i}x_h)\widetilde F_i(\mathbf x)$ gives
\begin{align*}
 F_i(\mathbf x)=\int_{\mathbb R^{B_i}}\Phi_i(\mathbf u_i)
   \exp\left(-\sum_{h\in B_i}(1+\mathrm i u_{(i,h)})x_h\right)
   \mathrm d\mathbf u_i ,
\end{align*}
where
\begin{align*}
\Phi_i(\mathbf u_i)
:=
\frac{1}{(2\pi)^{|B_i|}}
\int_{\mathbb R^{B_i}}
\widetilde F_i(\mathbf x)
\exp\left(
\sum_{h\in B_i}(1+\mathrm i u_{(i,h)})x_h
\right)
\d\mathbf x,
\end{align*}
and the $\Phi_i$ are rapidly decreasing, i.e. $|\Phi_i(\mathbf u_i)| \ll_{i,N} (1+\lVert \mathbf u_i \rVert_2)^{-N}$. Write $\Phi(\mathbf u)=\prod_i\Phi_i(\mathbf u_i)$, $z_\gamma=(1+\mathrm i u_\gamma)/L_{h,d}$ for $\gamma=(i,h)$, and $z_A=\sum_{\gamma\in A}z_\gamma$. We show that we can use Fourier inversion to write the main term of \eqref{eqn:masterlemmaproofexpanded} as the following integral of an Euler product, i.e.
\begin{align*}
 \rho_d\int_{\mathbb R^\Gamma}\Phi(\mathbf u)
                  \prod_p P_p(\mathbf z)\,\mathrm d\mathbf u,
\end{align*}
where $P_p(\mathbf{z})$ is computed below. For $p\nmid d$ let $U_p=\mathbb{F}_p$ if $\delta=0$, and $U_p=\mathbb{F}_p\setminus\{h_0\}$ if $\delta=1$. Then by expanding the products, we have
\begin{align}\label{eq:sieveP}
 P_p(\mathbf z)=\frac1{p-\delta}\sum_{t\in U_p}
   \prod_{\substack{(i,h)\in\Gamma\\h\equiv t\Mod p}}
                    (1-p^{-z_{(i,h)}}).
\end{align}
For $p\mid d$, we put $\epsilon_p=0$ if $p\mid d/d_0$, $\delta=1$ and $a\equiv h_0\pmod p$, and put
$\epsilon_p=1$ otherwise. Then, we have
\begin{align*}
 P_p(\mathbf z)=\left(1-\frac1p \right)^{1-\delta}\epsilon_p
 \prod_{\substack{(i,h)\in\Gamma\\h\ne a,\ h\equiv a\Mod p}}
                   (1-p^{-z_{(i,h)}}).
\end{align*}
To justify interchanging summation and integration, note that we have $\Re z_\gamma\ge (\log X)^{-1}$ and $\omega(d)\le K$, so we have
\begin{align*}
&\int_{\mathbb{R}^\Gamma} |\Phi(\mathbf u)| \sum_{\mathbf e \text{ compatible}} \prod_{(i,h) \in \Gamma} |e_{(i,h)}^{-z_{(i,h)}}| \times \left( \frac{1}{dq}\mathds{1}_{\delta=0}+\frac{1}{d_0\varphi(dq/d_0)} \mathds{1}_{\delta=1} \right) \d \mathbf u\\
&\le \int_{\mathbb{R}^\Gamma} |\Phi(\mathbf u)| \sum_{\mathbf e \text{ compatible}} \prod_{(i,h) \in \Gamma} e_{(i,h)}^{-1/\log X} \times \rho_d
\prod_{p\mid d}(1-1/p)^{1-\delta}
\prod_{p\mid q}\frac1{p-\delta} \d \mathbf u\\
 &\ll \rho_d \prod_{p\nmid d} \left(1+O \left(p^{-1-1/\log X}\right) \right)
 \int_{\mathbb R^\Gamma}|\Phi(\mathbf u)| \d\mathbf u\\
 &\ll \rho_d (\log X)^{O(1)}
 \int_{\mathbb R^\Gamma}|\Phi(\mathbf u)| \d\mathbf u
 <\infty,
\end{align*}
which justifies interchanging summation and integration by Fubini's Theorem. Moreover, by the rapid decay of $\Phi$,
\begin{align*}
 \rho_d\int_{\|\mathbf u\|_\infty>(\log X)^{1/6}}
 \left|\Phi(\mathbf u)\prod_pP_p(\mathbf z)\right|
 \d\mathbf u
 &\ll \rho_d (\log X)^{O(1)}
 \int_{\|\mathbf u\|_\infty>(\log X)^{1/6}}
 |\Phi(\mathbf u)|\d\mathbf u\\
 &\ll_A \rho_d (\log X)^{-A}
\end{align*}
for every $A>0$. We may therefore restrict the integral to $\|\mathbf u\|_\infty\le (\log X)^{1/6}$. 
We now express $P_p(\mathbf{z})$ in a more convenient form. Let
\begin{align}\label{eq:sieveQ}
 Q_p(\mathbf z) :=\prod_{h\in B}
 \prod_{\emptyset\ne A\subseteq\Gamma_h}
        (1-p^{-1-z_A})^{-(-1)^{|A|}}.
\end{align}
Observe that
\begin{align*}
    Q_p(\mathbf0)= \left( 1-\frac1p \right)^{|B|}, \qquad P_p(\mathbf 0)=\frac{p-\#(\mathcal H \mod{p})}{p-\delta} \quad (p \nmid d).
\end{align*}
For $p\mid d$, $P_p(\mathbf 0)=0$ if there is $h \neq a$ with $h \equiv a\Mod p$, and otherwise $P_p(\mathbf 0)=(1-1/p)^{1-\delta}$.
Therefore,
\begin{align*}
    \prod_p \frac{P_p(\mathbf 0)}{Q_p(\mathbf 0)}=\mathfrak S_d(\mathcal H).
\end{align*}
We claim that for $\lVert \mathbf u \rVert_\infty \le (\log X)^{1/6}$, we have
\begin{align}\label{eq:sieveratio}
 \prod_p\frac{P_p(\mathbf z)}{Q_p(\mathbf z)}
 =\mathfrak S_d(\mathcal H)+O\left((\log X)^{-1/6}(\log \log X)^{O(1)}\right).
\end{align}
Note that $|h-h'| \le 2C \log X$ for all $h,h' \in \mathcal H$, so if $p>2C\log X$ and $p \nmid d$, then $h \equiv h' \Mod{p}$ implies $h=h'$. Expanding \eqref{eq:sieveP} and \eqref{eq:sieveQ}, the terms of order $1/p$ in both are
\begin{align*}
 \frac1p\sum_{h\in B}\sum_{\emptyset\ne A\subseteq\Gamma_h}
                          (-1)^{|A|}p^{-z_A}.
\end{align*}
Thus $P_p(\mathbf z)/Q_p(\mathbf z)=1+O(p^{-2})$ for $\Re z_\gamma\ge0$. For $p>2C\log X$ and $p \mid d$, $P_p(\mathbf z)/Q_p(\mathbf z)=1+O(1/p)$, and there are at most $K$ such primes. Therefore,
\begin{align*}
    \prod_{p>2C \log X} \frac{P_p(\mathbf z)}{Q_p(\mathbf z)}=1+O((\log X)^{-1}).
\end{align*}
For $p\le 2C \log X$ with $p\nmid d$, we have $P_p(\mathbf z),Q_p(\mathbf{z}),Q_p(\mathbf z)^{-1}=1+O(p^{-1})$. For $p \nmid d$, call a nonempty set $A \subseteq \Gamma$ admissible at $p$ if there is a $t \in U_p$ such that $h \equiv t \Mod{p}$ for every $(i,h) \in A$. Writing $\gamma=(i,h)$ and recalling that $\Re z_\gamma\ge0$ and $\|\mathbf z\|_\infty\ll (\log X)^{-1/6}$, we have
\begin{align}
 \left|\frac{\partial}{\partial z_\gamma} P_p(\mathbf z) \right|
 &\le \frac{\log p}{p-\delta}
 \sum_{\substack{\gamma\in A\subseteq\Gamma\\
                 A\text{ admissible at }p}}
 p^{-\Re z_A}
 \ll \frac{\log p}{p}, \notag\\
 \left|\frac{1}{Q_p(\mathbf z)} \frac{\partial}{\partial z_\gamma} Q_p(\mathbf z)\right|
 &\le \log p
 \sum_{\gamma\in A\subseteq\Gamma_h}
 \frac{p^{-1-\Re z_A}}{1-p^{-1}}
 \ll \frac{\log p}{p}, \label{eqn:sameboundneededforpmidd}
 \end{align}
 and thus
 \begin{align*}
 \left|\frac{\partial}{\partial z_\gamma}\frac{P_p(\mathbf z)}{Q_p (\mathbf z)}\right|
 &\le \frac{1}{|Q_p(\mathbf z)|}
 \left(
 \left|\frac{\partial}{\partial z_\gamma}P_p(\mathbf z) \right|
 +|P_p(\mathbf z)|
 \left|\frac{1}{Q_p(\mathbf z)}\frac{\partial}{\partial z_\gamma} Q_p(\mathbf z)\right|
 \right)
 \ll \frac{\log p}{p},\\
 \left|\frac{P_p(\mathbf z)}{Q_p(\mathbf z)}
       -\frac{P_p(\mathbf0)}{Q_p(\mathbf0)}\right|
 &\le \sum_{\gamma\in\Gamma}|z_\gamma|
 \sup_{0\le t\le1}
 \left|\frac{\partial}{\partial z_\gamma}\frac{P_p(t \mathbf z)}{Q_p(t\mathbf z)}\right|
 \ll (\log X)^{-1/6}\frac{\log p}{p}.
\end{align*}
For $p\le 2C\log X$ with $p\mid d$, the triangle inequality gives
\begin{align*}
    |P_p(\mathbf z)|
\le 2^{|\Gamma|}, \quad
|\partial_\gamma P_p(\mathbf z)|
\le 2^{|\Gamma|-1}\log p, \quad
\left|\frac{P_p(\mathbf z)}{Q_p(\mathbf z)}\right|
\ll 1,
\end{align*}
where as before the implied constant may depend on $k$, $K$, and $|B_i|$. The same bound \eqref{eqn:sameboundneededforpmidd} gives
\begin{align*}
\left|\frac{\partial}{\partial z_\gamma}\frac{P_p(\mathbf z)}{Q_p(\mathbf z)}\right|
 &\ll \log p+\frac{\log p}{p}\ll\log p,\\
 \left|\frac{P_p(\mathbf z)}{Q_p(\mathbf z)}
       -\frac{P_p(\mathbf0)}{Q_p(\mathbf0)}\right|
 &\le \sum_{\gamma\in\Gamma}|z_\gamma|
 \sup_{0\le t\le1}
 \left|\frac{\partial}{\partial z_\gamma}\frac{P_p(t \mathbf{z})}{Q_p(t\mathbf z)}\right|
 \ll (\log X)^{-1/6}\log p.
\end{align*}
Telescoping the products and using $\omega(d)\le K$, we obtain
\begin{align*}
 &\left|
 \prod_{p\le 2C\log X}\frac{P_p(\mathbf z)}{Q_p(\mathbf z)}
 -
 \prod_{p\le 2C\log X}\frac{P_p(\mathbf0)}{Q_p(\mathbf0)}
 \right|\\
 &\ll
 (\log X)^{-1/6}
 \prod_{\substack{p\le 2C\log X\\p\nmid d}}\left(1+O\left(\frac 1p\right)\right)
 \Bigg(
 \sum_{\substack{p\le 2C\log X\\p\nmid d}}\frac{\log p}{p}
 +
 \sum_{\substack{p\le 2C\log X\\p\mid d}}\log p
 \Bigg)\\
 &\ll
 (\log X)^{-1/6}(\log \log X)^{O(1)}
 \bigl(\log(2C\log X)+K\log(2C\log X)\bigr)\\
 &\ll (\log X)^{-1/6}(\log \log X)^{O(1)},
\end{align*}
which proves \eqref{eq:sieveratio}. We express $\prod_p Q_p(\mathbf z)$ as a product of $\zeta$ functions, which can be evaluated conveniently. Write $v_\gamma=1+\mathrm i u_\gamma$ and $v_A=\sum_{\gamma\in A}v_\gamma$. Since $z_A=v_A/L_{h,d}$ for $A\subseteq\Gamma_h$, the expansion $\zeta(1+z)=z^{-1}(1+O(|z|))$ gives
\begin{align*}
    \prod_p Q_p(\mathbf z)
 =\prod_{h\in B}\prod_{\emptyset\ne A\subseteq\Gamma_h}
                   \zeta(1+z_A)^{(-1)^{|A|}}=\big(1+O((\log X)^{-1/6})\big)\prod_{h\in B}\frac{D_h(\mathbf u)}{L_{h,d}},
\end{align*}
where
\begin{align*}
    D_h(\mathbf u)&=\prod_{\emptyset\ne A\subseteq\Gamma_h}
                   v_A^{(-1)^{|A|+1}}, 
\end{align*}
and we used $\sum_{\emptyset\ne A\subseteq\Gamma_h}(-1)^{|A|+1}=1$. Moreover, since $\Re v_A=|A|$ we have
\begin{align*}
|D_h(\mathbf u)|
&\le
\prod_{\substack{A\subseteq\Gamma_h\\|A|\text{ odd}}}|v_A|\ll
(1+\|\mathbf u\|_\infty)^{2^{|\Gamma_h|-1}}.
\end{align*}
Therefore, using the rapid decay of $\Phi$, we get
\begin{align*}
\int_{\|\mathbf u\|_\infty\le (\log X)^{1/6}}
\Phi(\mathbf u)\prod_hD_h(\mathbf u)\,\mathrm d\mathbf u
&=\int_{\mathbb R^\Gamma}
     \Phi(\mathbf u)\prod_{h\in B}D_h(\mathbf u)\,\mathrm d\mathbf u+O_A((\log X)^{-A})\\
&=\mathcal C+O_A((\log X)^{-A}).
\end{align*}
Note that the earlier errors $O_A(\rho_d (\log X)^{-A})$ are harmless here since $\prod_h L_{h,d}\le (\log X)^{|B|}$.

We now prove \eqref{eq:sievederivatives}. If $\Gamma_h=\{\gamma\}$, with $\gamma=(i,h)$, then $D_h=v_\gamma$ and note that for $x_g \ge 0, g \in B_i$ Fourier inversion gives
\begin{align*}
 \int_{\mathbb R^{B_i}}
 \Phi_i(\mathbf u_i)v_\gamma
 \exp\Bigg(-\sum_{\substack{g\in B_i\\g\ne h}}
                   v_{(i,g)}x_g\Bigg)
 \d\mathbf u_i
 =
 -\frac{\partial F_i}{\partial x_h}(\mathbf x)
   \Bigg|_{x_h=0}.
\end{align*}
Now if $\Gamma_h=\{\gamma,\gamma'\}$, use
\begin{align*}
 D_h=\frac{v_\gamma v_{\gamma'}}{v_\gamma+v_{\gamma'}}
   =\int_0^\infty
          v_\gamma e^{-v_\gamma y_h}
          v_{\gamma'}e^{-v_{\gamma'}y_h}\,\mathrm dy_h .
\end{align*}
Applying this to every $h \in B$ gives \eqref{eq:sievederivatives}. Note that the exponential decay in $y_h$ and rapid decay in $\mathbf{u}$ justify the interchange of integrals.

We now insert the weight $w_{\mathcal H}^r$. We first show that for any fixed interval $I$,
\begin{align}
    \sum_{\substack{t\in I\log X\\ t\notin\mathcal H}}
       \mathfrak S_d(\mathcal H\cup\{t\})
 =\mathfrak S_d(\mathcal H)
       \big(|I|\log X+O((\log \log X)^{O(1)})\big). \label{eqn:sumofseriesovert}
\end{align}
Note $\mathfrak S_d(\mathcal H)=0$ implies $\mathfrak S_d(\mathcal H\cup\{t\})=0$. Otherwise, put $\nu_p=\#(\mathcal H\bmod p)$. For $t\notin\mathcal H$,
\begin{align*}
 \frac{\mathfrak S_d(\mathcal H\cup\{t\})}
      {\mathfrak S_d(\mathcal H)}
 =\prod_p(1+g_p(t)),
\end{align*}
where we define $g_p(t)$ by
\begin{align*}
  1+g_p(t)=\frac{p}{p-1}
 \begin{cases}
  \displaystyle 1-\frac{\mathbf 1_{t\Mod p\notin\mathcal H\Mod p}}{p-\nu_p},
       &p\nmid d, \\
  \mathbf 1_{t\not\equiv a\Mod p},&p\mid d .
 \end{cases}
\end{align*}
Thus
\begin{align*}
 \sum_{t\bmod p}g_p(t)
 &=
 \begin{cases}
  \displaystyle
  \frac{\nu_p}{p-1}
  -(p-\nu_p)\frac{\nu_p}{(p-1)(p-\nu_p)}=0,
     &p\nmid d, \\
  \displaystyle-1+\frac{p-1}{p-1}=0,&p\mid d,
 \end{cases}\\
 \sum_{t\bmod p}|g_p(t)|
 &=
 \begin{cases}
  \displaystyle\frac{2\nu_p}{p-1},&p\nmid d, \\
  2,&p\mid d.
 \end{cases}
\end{align*}
Enlarge $C$ so that $|t-h|\le 2C\log X$ for $t\in I\log X$ and $h\in\mathcal H$, and put
\begin{align*}
 P:=\prod_{\substack{p\le 2C\log X\ \text{or}\ p\mid d}}p,
 \qquad
 g_q(t):=\prod_{p\mid q}g_p(t),
 \qquad g_1(t):=1.
\end{align*}
We first restrict to the primes $p$ dividing $P$. Let $q>1$ satisfy $q\mid P$. The Chinese remainder theorem gives $\sum_{t\bmod q}g_q(t)=0$ and
\begin{align*}
 \left|\sum_{t\in I\log X}g_q(t)\right|
 &\le \sum_{t\bmod q}|g_q(t)|
 =\prod_{p\mid q}\sum_{b\bmod p}|g_p(b)|.
\end{align*}
Therefore,
\begin{align*}
 \Bigg|
 \sum_{t\in I\log X}\prod_{p\mid P}(1+g_p(t))
 -\#(I\log X\cap\mathbb Z)
 \Bigg|
 &= \Bigg|\sum_{\substack{q\mid P\\q>1}}\sum_{t\in I\log X}g_q(t)\Bigg|\\
 &\le
 \sum_{\substack{q\mid P\\q>1}}
 \prod_{p\mid q}\sum_{b\Mod p}|g_p(b)|\\
 &\le
 \prod_{p\mid P}
 \Bigg(1+\sum_{b\Mod p}|g_p(b)|\Bigg)\\
 &\le
 3^K\prod_{p\le 2C\log X}
 \left(1+\frac{2|\mathcal H|}{p-1}\right)
 \ll(\log \log X)^{O(1)}.
\end{align*}
To bound the contribution from $t \in \mathcal{H}$, we have
\begin{align*}
 0\le
 \sum_{t\in I\log X\cap\mathcal H}
 \prod_{p\mid P}(1+g_p(t))
 &\le |\mathcal H|\prod_{p\mid P}\frac p{p-1}
 \le |\mathcal H|\,2^K
       \prod_{p\le 2C\log X}\frac p{p-1}
 \ll\log \log X.
\end{align*}
Hence
\begin{align*}
 \sum_{\substack{t\in I\log X\\t\notin\mathcal H}}
 \prod_{p\mid P}(1+g_p(t))
 =|I|\log X+O((\log \log X)^{O(1)}).
\end{align*}
We now show $\prod_{p \nmid P}(1+g_p(t))-1$ is negligible. For $t\in I\log X\setminus\mathcal H$ and $p\nmid P$, we have $\nu_p=|\mathcal{H}|$ and $t \Mod{p} \notin \mathcal{H} \Mod{p}$, and
\begin{align*}
    \prod_{p \nmid P}(1+g_p(t))=\prod_{p \nmid P}\left( 1-\frac{|\mathcal H|}
              {(p-1)(p-|\mathcal H|)} \right)
        =\prod_{p \nmid P} \left( 1+O(p^{-2}) \right)
 =1+O((\log X)^{-1}).
\end{align*}
Therefore,
\begin{align*}
 \sum_{\substack{t\in I\log X\\t\notin\mathcal H}}
 \mathfrak S_d(\mathcal H\cup\{t\})
 &=
 \mathfrak S_d(\mathcal H)(1+O((\log X)^{-1}))
 \sum_{\substack{t\in I\log X\\t\notin\mathcal H}}
 \prod_{p\mid P}(1+g_p(t))\\
 &=
 \mathfrak S_d(\mathcal H)
 \bigl(|I|\log X+O((\log \log X)^{O(1)})\bigr).
\end{align*}
Expanding \eqref{eqn:weightwdefinition}, we have
\begin{align*}
 w_{\mathcal H}(m)^r
 &=
\prod_{I \in \mathcal{I}}\sum_{b\ge0}\frac1{b!}
 \sum_{\substack{
 E_1\cup\cdots\cup E_{2r}=[b]}}
 \sum_{\substack{
 t_1,\ldots,t_b\in (I\log X\cap\mathbb Z)\setminus\mathcal H\\
 t_1,\ldots,t_b\ \mathrm{distinct}}}
 \prod_{\ell=1}^{2r}
 \lambda_{F_{I,|E_\ell|}}
 \bigl(m;\{t_\nu:\nu\in E_\ell\}\bigr)\\
 &=
 \sum_{\substack{b_I\ge0\ (I\in\mathcal I)}}
 \frac1{\prod_{I\in\mathcal I}b_I!}
 \sum_{\substack{\bigcup_{\ell=1}^{2r}E_{I,\ell}=[b_I]\ (I\in\mathcal I)}}
 \\
 &\qquad\times
 \sum_{\substack{
 t_{I,\nu}\in(I\log X\cap\mathbb Z)\setminus\mathcal H
       \ (I\in\mathcal I,\ 1\le\nu\le b_I)\\
 t_{I,\nu}\ne t_{I,\nu'}\ (\nu\ne\nu')}}
 \prod_{I\in\mathcal I}\prod_{\ell=1}^{2r}
 \lambda_{F_{I,|E_{I,\ell}|}}
 \bigl(m;\{t_{I,\nu}:\nu\in E_{I,\ell}\}\bigr).
\end{align*}
We first fix the outer summation indices $(b_I)$ and $(E_{I,\ell})$. Put $b:=\sum_I b_I$ and relabel the variables $t_{I,\nu}$ as $t_1,\ldots,t_b$, retaining their interval labels $I_1,\ldots,I_b$. Since the intervals in $\mathcal I$ are pairwise disjoint, we have
\begin{align*}
 t_\nu\in(I_\nu\log X\cap\mathbb Z)\setminus\mathcal H,
 \qquad
 t_\nu\ne t_{\nu'}\quad(\nu\ne\nu'),
 \qquad
 \prod_{\nu=1}^b|I_\nu|
 =\prod_{I\in\mathcal I}|I|^{b_I}.
\end{align*}
Then, after expanding the $\lambda_{F_{I,|E_{J,\ell}|}}$ terms, for a term not to vanish we must have
\begin{align*}
 \frac{\log d}{\log X}+\sum_i\sigma_{i,d}+\sum_{I\in\mathcal I}\sum_{\ell=1}^{2r}\tau_I=\frac{\log d}{\log X}+\sum_i\sigma_{i,d}+2r\sum_I\tau_I
 &\le1-\eta.
 \end{align*}
Moreover, note that
 \begin{align*}
 \sum_{\substack{
 t_\nu\in I_\nu\log X\setminus\mathcal H\\
 t_1,\ldots,t_b\ \mathrm{distinct}}}1
 &\le\prod_{\nu=1}^b\#(I_\nu\log X\cap\mathbb Z)
 \ll (\log X)^b.
\end{align*}
We can therefore do the analogous computation as in $r=0$. Since $\{t_1,\ldots,t_b\}\cap\mathcal H=\varnothing$, the
integrals separate. Absorbing combinatorial coefficients into $c_*$ and the errors, we have
\begin{align*}
 &\sum_{\substack{
 t_\nu\in I_\nu \log X\setminus\mathcal H\\
 t_1,\ldots,t_b\ \mathrm{distinct}}}
 \Bigg[
 \frac{\rho_d}{(\log X)^b\prod_{h\in B}L_{h,d}}
 \Big(
 \mathfrak S_d(\mathcal H\cup\{t_1,\ldots,t_b\})
 \mathcal Cc_*
 +O\bigl((\log X)^{-1/6}(\log \log X)^{O(1)}\bigr)
 \Big)
 +R_{d,\mathbf t}
 \Bigg]\\
 &\quad=
 \frac{\rho_d}{\prod_{h\in B}L_{h,d}}
 \Bigg(
 \frac{\mathcal Cc_*}{(\log X)^b}
 \sum_{\substack{
 t_\nu\in I_\nu \log X\setminus\mathcal H\\
 t_1,\ldots,t_b\ \mathrm{distinct}}}
 \mathfrak S_d(\mathcal H\cup\{t_1,\ldots,t_b\})
 +O\bigl((\log X)^{-1/6}(\log \log X)^{O(1)}\bigr)
 \Bigg)+R_d^*.
\end{align*}
Here $c_*$ is independent of $\mathbf t$, and
\begin{align*}
 R_d^*
 &:=
 \sum_{\substack{
 t_\nu\in I_\nu \log X\setminus\mathcal H\\
 t_1,\ldots,t_b\ \mathrm{distinct}}}R_{d,\mathbf t}.
 \end{align*}
By the triangle inequality,
 \begin{align*}
 \sum_d|R_d^*|
 &\le
 \sum_{\substack{
 t_\nu\in I_\nu \log X\setminus\mathcal H\\
 t_1,\ldots,t_b\ \mathrm{distinct}}}
 \sum_d|R_{d,\mathbf t}|
 \ll_A (\log X)^b(\log X)^{-(A+b)}
 =(\log X)^{-A}.
\end{align*}
Using \eqref{eqn:sumofseriesovert} gives
\begin{align*}
 \frac1{(\log X)^b}
 \sum_{\substack{
       t_\nu\in I_\nu \log X\setminus\mathcal H\ (1\le\nu\le b)\\
       t_1,\ldots,t_b\ \mathrm{distinct}}}
 \mathfrak S_d(\mathcal H\cup\{t_1,\ldots,t_b\})
 &=
 \mathfrak S_d(\mathcal H)
 \left(
 \prod_{\nu=1}^b|I_\nu|
 +O\bigl((\log X)^{-1}(\log \log X)^{O(1)}\bigr)
 \right).
\end{align*}
Summing over $b_I$ and $E_{I,\ell}$ gives
\begin{align*}
 \mathbb E\left[w_{\mathcal H}^r\chi_d\prod_i\lambda_i\right]
 &=
 \frac{\rho_d}{\prod_{h\in B}L_{h,d}}
 \left(
 \mathfrak S_d(\mathcal H)\mathcal C\,c_r(w)
 +O\bigl((\log X)^{-1/6}(\log \log X)^{O(1)}\bigr)
 \right)+R_d,
\end{align*}
where $c_r(w)$ depends only on $r$ and the weight, and $\sum_d|R_d|\ll_A (\log X)^{-A}$. The same calculation gives
\begin{align*}
 \mathbb Ew^r=c_r(w)+o_X(1).
\end{align*}
We are left to evaluate $c_1(w)$. For $r=1$, the two sets $A,A'\subseteq I\log X$ contribute
\begin{align*}
 \int_{[0,\infty)^{A\cap A'}}
 f_{I,|A|}((y_h)_{h\in A})
 f_{I,|A'|}((y_h)_{h\in A'})
 \prod_{h\in A\cap A'}\mathrm dy_h
 =
 \begin{cases}
  0,&A\ne A',\\
  \|f_{I,j}\|_2^2,&A=A',\quad |A|=j,
 \end{cases}
\end{align*}
Here $y_h=0$ for $h\in A\triangle A'$. If $A\ne A'$, at least one factor vanishes, since each $f_{I,j}$ vanishes whenever any coordinate is zero. Note that for equal sets of size $j$, there are $j!$ matchings between the two ordered copies. Hence
\begin{align*}
 c_1(w)
 &=
 \prod_{I\in\mathcal I}
 \sum_{j\ge0}
 \frac{j!}{(j!)^2}|I|^j\|f_{I,j}\|_2^2=
 \prod_{I\in\mathcal I}
 \sum_{j\ge0}\frac{|I|^j}{j!}\|f_{I,j}\|_2^2,
\end{align*}
as required, and so we are done.
\end{proof}
The next lemma evaluates the average of the singular series $\mathfrak{S}(\{h_1,\ldots,h_k\})$.
\begin{lem}[Averaging the singular series]\label{lem:singularaverage}
Let $I_1,\ldots,I_k$ be fixed bounded intervals, not necessarily distinct. Then
\begin{align*}
 \sum_{\substack{h_i\in I_i\log X \ (1\le i\le k)\\
                 h_1,\ldots,h_k\ \mathrm{distinct}}}
 \mathfrak S(\{h_1,\ldots,h_k\})
 &=(\log X)^k\prod_{i=1}^k|I_i|
   +O\bigl((\log X)^{k-1}(\log \log X)^{O(1)}\bigr).
\end{align*}
\end{lem}
\begin{proof}
Note that \eqref{eqn:sumofseriesovert} with $d=1$ gives
\begin{align*}
 \sum_{\substack{t\in I\log X\\t\notin\mathcal H}}
 \mathfrak S(\mathcal H\cup\{t\})
 =\mathfrak S(\mathcal H)
  \bigl(|I|\log X+O((\log \log X)^{O(1)})\bigr).
\end{align*}
Therefore, we have
\begin{align*}
 \sum_{\substack{h_i\in I_i\log X\ (1\le i\le k)\\
                  h_1,\ldots,h_k\ \mathrm{distinct}}}
 \mathfrak S(\{h_1,\ldots,h_k\})
 &=
 \bigl(|I_k|\log X+O((\log \log X)^{O(1)})\bigr)
 \sum_{\substack{h_i\in I_i\log X\ (1\le i<k)\\
                  h_1,\ldots,h_{k-1}\ \mathrm{distinct}}}
 \mathfrak S(\{h_1,\ldots,h_{k-1}\})\\
 &=(\log X)^k\prod_{i=1}^k|I_i|
       +O\bigl((\log X)^{k-1}(\log \log X)^{O(1)}\bigr),
\end{align*}
by induction, and we are done.
\end{proof}
\noindent For a smooth compactly supported function $f:\mathbb{R}^{k+1}\to \mathbb{R}$, define the function $Tf:\mathbb{R}^k \to \mathbb{R}$ by
\begin{align*}
 (Tf)(\mathbf x):=\int_0^\infty f(\mathbf x,u) \d u.
\end{align*}
For $a=0,1,2$, put
\begin{align}
 f^{[a]}_{I,j}
 &:=\sum_{q=0}^a\binom aq T^q f_{I,j+q}, \qquad
 B_I(a)
 :=|I|^a\sum_{j\ge0}\frac{|I|^j}{j!}
                 \|f^{[a]}_{I,j}\|_2^2.
 \label{eq:BI-definition}
\end{align}
Here, the norm $\lVert \cdot \rVert_2$ is over $\mathbb R_{\ge0}^j$, and for $j=0$ it is the absolute value. Let $\tau_*:=\sum_{I\in\mathcal I}\tau_I$.
\begin{lem}[Choice of the functions]\label{lem:choice-functions}
Let $I$ and $\tau_I>0$ be fixed. For every $b\ge0$ and $\varepsilon>0$, there exist $f_{I,0}\in\mathbb R$ and real-valued symmetric functions
\begin{align*}
 f_{I,j}\in C_c^\infty\left(
 \left\{\mathbf u\in(0,\infty)^j:
 \sum_{\nu=1}^j u_\nu<\tau_I\right\}\right)
\qquad(j\ge1),
\end{align*}
only finitely many of which are nonzero, such that
\begin{align*}
 B_I(0)=1,\qquad |B_I(1)-b|<\varepsilon,\qquad
 |B_I(2)-b^2|<\varepsilon.
\end{align*}
\end{lem}
\begin{proof}
Write $c=\sqrt b-\sqrt{|I|}$, and for convenience write $f_j:=f_{I,j}$. If $c=0$, take $f_0=1$ and $f_j=0$ for $j\ge1$. Suppose $c\ne0$. Choose $g\in C_c^\infty((0,\infty))$, $g\ge0$, with
\begin{align*}
 \int_0^\infty g^2=1,\qquad
 \int_0^\infty g=|c|,\qquad
 \int_0^\infty t g(t)^2\d t<\tau_I/4.
\end{align*}
Indeed such a function exists. For $R$ large, if $g(t)$ is a smooth truncation of $1/t$ to $[1,R]$ with $\lVert g \rVert_2=1$, then
\begin{align*}
 \frac{\int_0^\infty t g(t)^2\d t}
      {(\int_0^\infty g(t)\d t)^2}
 \ll\frac1{\log R}.
\end{align*}
We can take $R$ large and dilate by $g(t)\mapsto a^{-1/2}g(t/a)$ for a suitable $a$ to obtain $\int g=|c|$.\\
Choose a smooth $0\le\chi\le1$, equal to 1 on $[0,\tau_I/2]$ and 0 on $[3\tau_I/4,\infty)$. For an integer $n\to\infty$, put $\ell=\lfloor\sqrt n\rfloor$,
\begin{align*}
 g_j(\mathbf t):=\prod_{\nu=1}^j\sqrt n\,g(nt_\nu),
 \qquad
 f_j(\mathbf t):=
 \frac{\operatorname{sgn}(c)^j}
      {\sqrt{\ell|I|^j/j!}}
 \chi(t_1+\cdots+t_j)g_j(\mathbf t)
 \quad(n-\ell<j\le n),
\end{align*}
and set all other $f_j$ to zero. For $1\le j\le n$, put
\begin{align*}
 m_j:=\frac jn\int_0^\infty u\,g(u)^2\d u<\frac{\tau_I}{4}.
\end{align*}
Since $g_j(\mathbf t)^2=\prod_{\ell=1}^j n\,g(nt_\ell)^2$ and $\int_0^\infty g(u)^2\d u=1$, we have
\begin{align*}
 \int_{[0,\infty)^j}
 \left(\sum_{\ell=1}^j t_\ell\right)
 g_j(\mathbf t)^2\d\mathbf t
 &=m_j,\\
 \int_{[0,\infty)^j}
 \left(\sum_{\ell=1}^j t_\ell-m_j\right)^2
 g_j(\mathbf t)^2\d\mathbf t
 &=
 \frac{j}{n^2}
 \left(
 \int_0^\infty u^2g(u)^2\d u
 -
 \left(\int_0^\infty ug(u)^2\d u\right)^2
 \right)
 \ll_g n^{-1}.
\end{align*}
As $0\le\chi\le1$ and $\chi(s)=1$ for $s\le\tau_I/2$, we therefore have
\begin{align*}
 \left\|
 \left(1-\chi\left(\sum_{\ell=1}^j t_\ell\right)\right)g_j
 \right\|_2^2
 &\le
 \int_{\substack{\mathbf t\in[0,\infty)^j\\
                 \sum_\ell t_\ell>\tau_I/2}}
 g_j(\mathbf t)^2\d\mathbf t\le
 \frac{16}{\tau_I^2}
 \int_{[0,\infty)^j}
 \left(\sum_{\ell=1}^j t_\ell-m_j\right)^2
 g_j(\mathbf t)^2\d\mathbf t
 \ll_{g,\tau_I}n^{-1}.
\end{align*}
Taking square roots gives
\begin{align*}
 \left\|
 \left(1-\chi\left(\sum_{\ell=1}^j t_\ell\right)\right)g_j
 \right\|_2
 \ll_{g,\tau_I}n^{-1/2}.
\end{align*}
For $0\le q\le2$ and $n-\ell<j\le j+q\le n$, choose a fixed $B>0$ with $\operatorname{supp} g \subseteq [0,B]$. Cauchy--Schwarz in the last $q$ coordinates gives
\begin{align*}
\left\|T^q\left[
\left(1-\chi\left(\sum_{\nu=1}^{j+q}t_\nu\right)\right)g_{j+q}
\right]\right\|_2
&\le
\left(\frac Bn\right)^{q/2}
\left\|
\left(1-\chi\left(\sum_{\nu=1}^{j+q}t_\nu\right)\right)g_{j+q}
\right\|_2
\ll n^{-(q+1)/2}.
\end{align*}
Using $T^qg_{j+q}=(|c|/\sqrt n)^qg_j$ and the definition of $f_{j+q}$, we have
\begin{align}
 \left\lVert\sqrt{\frac{\ell|I|^j}{j!}}T^q f_{j+q}
 -\operatorname{sgn}(c)^j
   \left(\frac c{\sqrt{|I|}}\right)^q
   \sqrt{\frac{(j+q)!}{j!n^q}}g_j\right\rVert_2
   &\ll \sqrt{\frac{(j+q)!}{j!|I|^q}}n^{-(q+1)/2}\ll n^{-1/2}. \label{eqn:centralindicesestimate}
\end{align}
Moreover, for $0\le q\le a\le2$ and $n-\ell<j+q\le n$ we have
\begin{align*}
 \sqrt{\frac{|I|^j}{j!}}\|T^qf_{j+q}\|_2
 &\le
 \frac1{\sqrt\ell}
 \left(\frac{|c|}{\sqrt{|I|}}\right)^q
 \sqrt{\frac{(j+q)!}{j!\,n^q}}
 \le
 \frac1{\sqrt\ell}
 \left(\frac{|c|}{\sqrt{|I|}}\right)^q.
\end{align*}
Also, since $f_j=0$ unless $n-\ell<j\le n$, we have
\begin{align} \label{eqn:upperboundboundaryindices}
 |I|^a
 \left( \sum_{n-\ell-a<j\le n-\ell}+\sum_{n-a<j\le n} \right) \frac{|I|^j}{j!} \left\|\sum_{q=0}^a\binom aq T^qf_{j+q}\right\|_2^2
 &\le \frac{2a|I|^a}{\ell} \left(1+\frac{|c|}{\sqrt{|I|}}\right)^{2a}
 =O(\ell^{-1}).
\end{align}
Uniformly on $n-\ell<j \le n-a$ and $0 \le q \le a \le 2$, we have $\sqrt{(j+q)!/(j!n^q)}=1+O(\ell/n)=1+O(n^{-1/2})$.
Therefore, using \eqref{eqn:centralindicesestimate} and \eqref{eqn:upperboundboundaryindices} we have for $a=0,1,2$,
\begin{align*}
 B_I(a) &= |I|^a\sum_{n-\ell<j\le n-a} \frac{|I|^j}{j!} \left\|\sum_{q=0}^a\binom aq T^qf_{j+q}\right\|_2^2
 +O(\ell^{-1})\\
 &= \frac{|I|^a}{\ell} \sum_{n-\ell<j\le n-a} \left[ \left(\sum_{q=0}^a\binom aq \left(\frac c{\sqrt{|I|}}\right)^q\right)^2 +O(n^{-1/2}) \right] +O(\ell^{-1})\\
 &= \frac{\ell-a}{\ell} |I|^a\left(1+\frac c{\sqrt{|I|}}\right)^{2a}+O(n^{-1/2}+\ell^{-1})\\
 &=|I|^a\left(1+\frac c{\sqrt{|I|}}\right)^{2a}+o(1)\\
 &=b^a+o(1).
\end{align*}
Thus, we choose $n$ large and replace every $f_j$ by $f_j/\sqrt{B_I(0)}$, and we are done.
\end{proof}

\begin{lem}[Moments of Prime Sums]\label{lem:prime-coordinates}
Let $M\ge10$, and let $w$ be defined by \eqref{eqn:weightwdefinition}, with $\tau_*:=\sum_I\tau_I\le M^{-2}$ and $B_I(0)=1$ for every $I\in\mathcal I$. Then
\begin{align*}
 \mathbb Ew=1+o_X(1),\qquad \mathbb Ew^2=c_2(w)+o_X(1)=O_w(1).
\end{align*}
Assume \eqref{eqn:elliothalberstam}. Let $G$ be a fixed real function, smooth on $[0,\infty)$ and supported in $[0,R]$ with $G(0)=1$ and $2R+2\tau_*<1$.For every $I\in\mathcal I$,
\begin{align}
 \mathbb E_wP_I&=B_I(1)+o_X(1), \label{eq:prime-first-moment}\\
 \mathbb E_wP_I^2 &\le B_I(1)+B_I(2)\int_0^\infty|G'(u)|^2\d u+o_X(1). \label{eq:primesecondmoment}
\end{align}
\end{lem}
\begin{proof}
Apply Lemma \ref{lem:sieveproducts} with $d=1$, $k=0$, $B=\emptyset$, and $r=1,2$. Since $4\tau_*\le4M^{-2}<1$,
\begin{align*}
 \mathbb Ew=c_1(w)+o_X(1)=\prod_I B_I(0)+o_X(1)=1+o_X(1), \qquad \mathbb Ew^2=c_2(w)+o_X(1).
\end{align*}
We now prove \eqref{eq:prime-first-moment} and \eqref{eq:primesecondmoment}. Fix $a\in\{1,2\}$ and distinct $h_1,\ldots,h_a\in I\log X$, and put $\mathcal A=\{h_1,\ldots,h_a\}$. Define
\begin{align*}
 F^{(a)}_{I,j}(\mathbf x) &:=\sum_{q=0}^a\binom aq F_{I,j+q}(\mathbf x,\underbrace{0,\ldots,0}_{q}), \qquad \partial F^{(a)}_{I,j} =f^{[a]}_{I,j}.
\end{align*}
Let $w^{[a]}$ be the weight defined as in \eqref{eqn:weightwdefinition}, with $F_{I,j}$ replaced by $F^{(a)}_{I,j}$. These functions satisfy the assumptions of Lemma \ref{lem:sieveproducts} with the same parameters, so it can be applied to the weight $w^{[a]}$ as well. Note that
\begin{align}
    c_1(w^{[a]})= \sum_{j\ge0}\frac{|I|^j}{j!}\|f^{[a]}_{I,j}\|_2^2 =\frac{B_I(a)}{|I|^a}. \label{eqn:c1expressionprime}
\end{align}
If $m+h_\nu$ is prime, then for sufficiently large $X$, any $d \mid m+h_{\nu}$ with $d \le X/2$ must be $d=1$. Therefore, we have
\begin{align}
    w(m)=w^{[a]}_{\mathcal A}(m)
 \qquad(\text{if }m+h_1,\ldots,m+h_a\text{ are all prime}). \label{eq:equalweightsprime}
\end{align}
For $a=1$, we apply Lemma \ref{lem:sieveproducts} with $d=1$ and note $\mathcal C=\rho_d=\mathfrak{S}(\{h_1\})=1$, so
\begin{align*}
 \mathbb E[w\Lambda_{\mathbb{P}}(m+h)] =\mathbb E[w^{[1]}_{\{h\}}\Lambda_{\mathbb{P}}(m+h)]
 =\frac{B_I(1)}{|I|}+o_X(1),
\end{align*}
uniformly in $h \in I \log X$. Summing over $h$ and dividing by $\log X \cdot\mathbb Ew$ proves
\eqref{eq:prime-first-moment}. To prove \eqref{eq:primesecondmoment}, write
\begin{align*}
 \lambda_G(n):=\sum_{e\mid n}\mu(e)G\left(\frac{\log e}{\log X}\right),
 \qquad J_G:=\int_0^\infty|G'(u)|^2\d u.
\end{align*}
Since $R<1$, we have $\mathds1_{n\text{ prime}}\le\lambda_G(n)^2$ for $n>X$. For distinct $h_1,h_2\in I\log X$, put $\mathcal A=\{h_1,h_2\}$. By nonnegativity of $w^{[2]}_{\mathcal A}$ and Lemma \ref{lem:sieveproducts},
\begin{align*}
 \frac1{(\log X)^2}\mathbb E[ w\Lambda_{\mathbb{P}}(m+h_1)\Lambda_{\mathbb{P}}(m+h_2)]
 &\le \frac{1+O((\log X)^{-1})}{\log X} \mathbb E[w^{[2]}_{\mathcal A}\Lambda_{\mathbb{P}}(m+h_1) \lambda_G(m+h_2)^2]\\
 &= \frac1{(\log X)^2}\left( \mathfrak S(\mathcal A)\frac{B_I(2)}{|I|^2}J_G+o_X(1) \right),
\end{align*}
uniformly in $h_1,h_2 \in I \log X$. Summing over $h_1,h_2$ and applying Lemma \ref{lem:singularaverage} bounds the off-diagonal contributions $h_1 \ne h_2$ by $B_I(2)J_G+o_X(1)$. The diagonal contribution $h_1=h_2$ is
\begin{align*}
 \frac1{(\log X)^2\mathbb Ew}\sum_{h\in I\log X}  \mathbb E[w\Lambda_{\mathbb{P}}(m+h)^2]
 =(1+O((\log X)^{-1}))\mathbb E_wP_I.
\end{align*}
This proves \eqref{eq:primesecondmoment}.
\end{proof}
\begin{lem}[Prime counts outside the weight intervals]
\label{lem:externalmoments}
Assume \eqref{eqn:elliothalberstam}. Let $w$ be given by \eqref{eqn:weightwdefinition} and satisfy $B_I(0)=1$ for every $I\in\mathcal I$. Let $S,T,U$ be fixed pairwise disjoint intervals, disjoint from every member of $\mathcal I$, and write $s=|S|$, $t=|T|$, $u=|U|$. For $0<\xi<1$, put
\begin{align*}
 R_\xi(S):=\sum_{h\in S\log X} \mathds1_{P^-(m+h)>X^\xi}.
\end{align*}
Then
\begin{align}
 \mathbb E_wP_S&=s+o_X(1), &\mathbb E_wR_\xi(S)^4&\ll_{s,\xi}1,
 \label{eq:externalroughmoments}\\
 \mathbb E_wP_S^4&\ll_s1, &\mathbb E_w[P_SP_TP_U]&\le Cstu,
 \label{eq:externalprimemoments}\\
 \mathbb E[w^2P_S^2]&\ll_{w,s}1, \label{eq:mixedweightprimemoment}
\end{align}
for all sufficiently large $X$, where $C$ is absolute.
\end{lem}
\begin{proof}
For $h\in S\log X$, we have $w_{\{h\}}=w$. Applying Lemma \ref{lem:sieveproducts} gives
\begin{align*}
 \mathbb E_wP_S =\frac1{\log X \cdot \mathbb Ew}\sum_{h\in S\log X} \mathbb E[w\Lambda_{\mathbb{P}}(m+h)]
 =\frac1{\log X}\sum_{h\in S\log X}(1+o_X(1))=s+o_X(1).
\end{align*}
Put $\sigma_\xi:=\min(1/10,\xi/2)$. Choose a fixed $G_\xi$, smooth on $[0,\infty)$ and supported in $[0,\sigma_\xi]$, with $G_\xi(0)=1$, and put $J_\xi:=\int |G_\xi'|^2$. Then
\begin{align*}
 \mathds1_{P^-(n)>X^\xi}\le\lambda_{G_\xi}(n)^2,
 \qquad 2\tau_*+2j\sigma_\xi<1\quad(1\le j\le4).
\end{align*}
By Lemmas \ref{lem:sieveproducts} and \ref{lem:singularaverage},
\begin{align*}
 \mathbb E_w \sum_{\substack{h_1,\ldots,h_j\in S\log X\\ h_1,\ldots,h_j\ \mathrm{distinct}}}
 \prod_{\nu=1}^j\lambda_{G_\xi}(m+h_\nu)^2
 &= \frac{J_\xi^j}{(\log X)^j} \sum_{\substack{h_1,\ldots,h_j\in S\log X\\ h_1,\ldots,h_j\ \mathrm{distinct}}}
 \mathfrak S(\{h_1,\ldots,h_j\})+o_X(1)
 =(sJ_\xi)^j+o_X(1).
\end{align*}
Putting $(a_1,a_2,a_3,a_4)=(1,7,6,1)$, expanding $R_\xi(S)^4$ gives
\begin{align*}
 \mathbb E_wR_\xi(S)^4 &\le\sum_{j=1}^4 a_j(sJ_\xi)^j+o_X(1)
 \ll_{s,\xi} 1.
\end{align*}
Since $P_S\le(1+O((\log X)^{-1}))R_{1/2}(S)$, this also gives $\mathbb E_wP_S^4\ll_s1$.

\noindent Fix a smooth $G$ supported in $[0,1/10]$, with $G(0)=1$, and put $J:=\int_0^\infty|G'|^2$.
Since $S,T,U$ are disjoint and $2\tau_*+6/10<1$, we have
\begin{align*}
 \mathbb E_w[P_SP_TP_U]
 &\le(1+O((\log X)^{-1})) \mathbb E_w\sum_{\substack{h_1\in S\log X,h_2\in T\log X,h_3\in U\log X}}
           \lambda_G(m+h_1)^2\lambda_G(m+h_2)^2\lambda_G(m+h_3)^2\\
 &=stuJ^3+o_X(1)\le Cstu,
\end{align*}
for all sufficiently large $X$, with $C=2J^3$. Finally, we apply Lemma \ref{lem:sieveproducts} with $r=2$ and use $4\tau_*+4/10<1$ to get
\begin{align*}
 \mathbb E[w^2P_S^2]  \le c_2(w)(sJ+s^2J^2)+o_X(1)\ll_{w,s}1,
\end{align*}
and we are done
\end{proof}
\begin{proof}[Proof of Proposition \ref{prop:propertiesofsieveweights}]
Put $N_{\mathcal I}=|\mathcal I|$ and $\varepsilon=(100N_{\mathcal I}M^2)^{-1}$.
Apply Lemma \ref{lem:choice-functions} for each $I$, with
\begin{align*}
 b_I=\begin{cases}
 M,&I\in\{A_0,A_1\},\\
 0,&I\notin\{A_0,A_1\}.
 \end{cases}
\end{align*}
Thus $B_I(0)=1$, $|B_I(1)-b_I|<\varepsilon$, and $|B_I(2)-b_I^2|<\varepsilon$. Lemma \ref{lem:prime-coordinates}
gives \eqref{eqn:expectationofw} and, for sufficiently large $X$,
\begin{align*}
 |\mathbb E_wP_{A_i}-M|\le2\varepsilon, \quad
 \sum_{I\in \mathcal{I} \setminus\{A_0,A_1\}}\mathbb E_wP_I
 &\le2N_{\mathcal I}\varepsilon\le M^{-1}.
\end{align*}
To prove \eqref{eqn:expectationofprimesinitial}, we wish to use \eqref{eq:primesecondmoment}. To choose a suitable function $G$, we make the following definitions. Fix a smooth $0\le g_M\le1$, supported in $(0,1/2-1/M)$ and equal to one on $[1/M,1/2-2/M]$. Put
\begin{align*}
 A_M:=\int_0^\infty g_M(u)\d u,
 \qquad
 G_M(t):=\frac1{A_M}\int_t^\infty g_M(u)\d u.
\end{align*}
Then $G_M(0)=1$, $\operatorname{supp}(G_M|_{[0,\infty)}) \subseteq[0,1/2-1/M]$, and
\begin{align}
 \int_0^\infty|G_M'|^2 &=\frac{\int_0^\infty g_M^2}{A_M^2}
 \le\frac1{A_M}
 \le\frac1{1/2-3/M}
 \le2+\frac{30}{M},\label{eq:GMsquareintegral}\\
 \sup_{t\ge0}|G_M(t)-(1-2t)_+|
 &\le\int_0^{1/2}(2-g_M(u)/A_M)_+\d u
 \le1-2A_M\le\frac6M.
 \label{eq:GMbounds}
\end{align}
Here $\int_\mathbb{R} g_M/A_M=\int_\mathbb{R} 2\mathds1_{[0,1/2]}=1$. Since
\begin{align*}
 2(1/2-1/M)+2\tau_*
 \le1-2/M+2/M^2<1,
\end{align*}
we may use $G=G_M$ in \eqref{eq:primesecondmoment}. By \eqref{eq:GMsquareintegral},
\begin{align*}
 \frac1{M^2}\mathbb E_wP_{A_i}^2
 &\le\frac{M+\varepsilon
       +(M^2+\varepsilon)(2+30/M)+o_X(1)}{M^2}
       \le2+\frac{100}{M}
\end{align*}
for sufficiently large $X$. This proves \eqref{eqn:expectationofprimesinitial} and \eqref{eqn:suppressprimes}. Finally, \eqref{eqn:expectationofprimesother} follows from Lemma \ref{lem:externalmoments}.
\end{proof}
\section{Parity of Rough Numbers}
\label{sec:mobiussign}
We prove Proposition \ref{prop:parityroughnumbers}. Assume \eqref{eqn:elliothalberstam}, fix $0<\xi<1/100$ and $M\ge12/\xi$, and let $w$ be the weight constructed in Proposition \ref{prop:propertiesofsieveweights}. Let $S$ be a fixed interval disjoint from every member of $\mathcal I$, and recall
\begin{align*}
 \tau_*:=\sum_{I\in\mathcal I}\tau_I\le M^{-2}.
\end{align*}
Thus $B_I(0)=1$ for every $I\in\mathcal I$ and $c_1(w)=1$. Let $G_M$ be the function constructed in the proof of
Proposition \ref{prop:propertiesofsieveweights}. For $j\ge1$, define
\begin{align*}
 \mathcal D_j
 &:=\left\{d\le X^{1-\xi}:\mu^2(d)=1,\ \omega(d)=j-1,
                    \ p\mid d\Longrightarrow p>X^\xi\right\},\\
 \alpha_d&:=1-\frac{\log d}{\log X},\\
 U_j(m)
 &:=\sum_{h\in S\log X}
     \sum_{\substack{d\in\mathcal D_j\\d\mid m+h}}
       \mathds{1}_{(m+h)/d\text{ prime}}
       \mathds{1}_{((m+h)/d,d)=1},\\
 V_j(m)
 &:=\sum_{h\in S\log X}
     \sum_{\substack{d\in\mathcal D_j\\d\mid m+h}}
     \Bigg(
       \sum_{\substack{e\mid m+h\\(e,d)=1}}
       \mu(e)G_M\left(\frac{\log e}{\alpha_d\log X}\right)
     \Bigg)^2.
\end{align*}
Here $\mathcal D_1=\{1\}$. The next lemma evaluates the averages of $U_j$ and $P_{A_i}V_j$.
\begin{lem}[Averages of Prime Sums]
\label{lem:quotientaverages}
Put
\begin{align*}
 J_M:=\int_0^\infty |G_M'(t)|^2\d t\le2+30M^{-1}.
\end{align*}
For every fixed $j\ge1$ and $i\in\{0,1\}$,
\begin{align}
 \mathbb E_wU_j  &=|S|\sum_{d\in\mathcal D_j}\frac1{d\alpha_d}+o_X(1),
 \label{eq:quotientprimeaverage}\\
 \frac1M\mathbb E_w[P_{A_i}V_j]  &=\frac1M\mathbb E_wP_{A_i}\cdot J_M\,|S| \sum_{d\in\mathcal D_j}\frac1{d\alpha_d}+o_X(1).
 \label{eq:quotientsieveaverage}
\end{align}
\end{lem}

\begin{proof}
Put $s:=|S|$. We have
\begin{align}
 \xi\le\alpha_d\le1,\qquad \sum_{d\in\mathcal D_j}\frac1{d\alpha_d} &\le\frac1{\xi(j-1)!}
       \Bigg(\sum_{X^\xi<p\le X}\frac1p\Bigg)^{j-1}
 \ll_{\xi,j}1.
 \label{eq:largedivisorsum}
\end{align}
Let $\mathcal Q_\xi$ be the set of $m\in(X,2X]\cap\mathbb Z$ for which $p^2\mid m+h$ for some $h\in S\log X$ and prime $p>X^\xi$. For sufficiently large $X$, all the integers $m+h$ lie in $(X,3X]$, so
\begin{align}
 \frac{\#\mathcal Q_\xi}{X} &\ll_s (\log X)\sum_{X^\xi<p\le\sqrt{3X}} \left(\frac1{p^2}+\frac1X\right)
 \ll_s (\log X)(X^{-\xi}+X^{-1/2}),\notag\\
 \mathbb P_w(m \in \mathcal Q_\xi) &\le\frac{(\mathbb Ew^2)^{1/2}}{\mathbb Ew} \left(\frac{\#\mathcal Q_\xi}{X}\right)^{1/2}
 =o_X((\log X)^{-A}).
 \label{eq:largesquareexception}
\end{align}
For \eqref{eq:quotientprimeaverage}, apply Lemma \ref{lem:sieveproducts} with $r=1$, $B_1=\varnothing$, $F_1=1$, $\mathcal H=\{h\}$, $a=h_0=h$ and $d_0=d$. Here $w_{\{h\}}=w$, $\mathfrak S_d(\{h\})=\mathcal C=1$, $\rho_d=1/d$, and
\begin{align*}
 \frac{\log d}{\log X}+2\tau_* \le 1-\xi+2M^{-2}\le1-\xi/2.
\end{align*}
Therefore, uniformly for $h\in S\log X$ and $d\in\mathcal D_j$ we have
\begin{align*}
 \mathbb E\left[ w\mathds{1}_{d\mid m+h}\Lambda_{\mathbb{P}}((m+h)/d) \right]
 =\frac{1+o_X(1)}d.
\end{align*}
Define
\begin{align*}
 \widetilde U_j :=\sum_{h\in S\log X} \sum_{\substack{d\in\mathcal D_j\\d\mid m+h}} \frac{\Lambda_{\mathbb{P}}((m+h)/d)}{\alpha_d\log X}.
\end{align*}
Using \eqref{eq:largedivisorsum},
\begin{align*}
 \mathbb E_w\widetilde U_j &=\frac1{\mathbb Ew} \sum_{h\in S\log X}\sum_{d\in\mathcal D_j} \frac{1+o_X(1)}{d\alpha_d\log X}=s\sum_{d\in\mathcal D_j}\frac1{d\alpha_d}+o_X(1),\\
 \frac{\log((m+h)/d)}{\alpha_d\log X} &=1+\frac{\log((m+h)/X)}{\alpha_d\log X} =1+O_\xi((\log X)^{-1}).
\end{align*}
For each $m+h\le 3X$, the number of divisors in $\mathcal D_j$ is $O_{\xi,j}(1)$. If $((m+h)/d,d)>1$, then since $d \in \mathcal{D}_j$ we must have $m \in \mathcal{Q}_\xi$. Hence
\begin{align*}
 \left|\mathbb E_wU_j-\mathbb E_w\widetilde U_j\right| &\ll_{s,\xi,j} (\log X)^{-1}\mathbb E_w\widetilde U_j
 +(\log X)\mathbb P_w(m \in \mathcal Q_\xi) =o_X(1),
\end{align*}
proving \eqref{eq:quotientprimeaverage}. For \eqref{eq:quotientsieveaverage}, let $w_i^{[1]}$ be obtained from \eqref{eqn:weightwdefinition}, by replacing $F_{A,k}$ by $F^{(1)}_{A_i,k}(\mathbf x)$ for each $k$ defined by
\begin{align*}
 F^{(1)}_{A_i,k}(\mathbf x) := F_{A_i,k}(\mathbf x)+F_{A_i,k+1}(\mathbf x,0),
\end{align*}
leaving all other intervals unchanged. \eqref{eqn:c1expressionprime} and \eqref{eq:equalweightsprime} from the proof of Lemma \ref{lem:prime-coordinates} give, for $b\in A_i\log X$ and $h\in S\log X$,
\begin{align*}
 c_1(w_i^{[1]})&=\frac{B_{A_i}(1)}{|A_i|}, \qquad w\Lambda_{\mathbb{P}}(m+b) =(w_i^{[1]})_{\{h,b\}}\Lambda_{\mathbb{P}}(m+b).
\end{align*}
Apply Lemma \ref{lem:sieveproducts} to this weight with
\begin{align*}
 \begin{gathered}
 r=1,\quad B_1=B_2=\{h\},\quad F_1=F_2=G_M,\\
 L_{h,d}=\alpha_d\log X,\quad a=h,\quad h_0=b,\quad d_0=1.
 \end{gathered}
\end{align*}
Also, $(\log X)^{1/3}\le\alpha_d\log X\le\log X$ for sufficiently large $X$, and
\begin{align*}
 \frac{\log d}{\log X} + 2\alpha_d \left(\frac12-\frac1M \right)+2\tau_*
 &=1-\frac{2\alpha_d}{M}+2\tau_*\le1-\frac\xi M.
\end{align*}
Since $B_1=B_2=\{h\}$ and $F_1=F_2=G_M$, $\eqref{eq:sievederivatives}$ gives $\mathcal C=\int(-G_M')^2=J_M$.
Thus
\begin{align}
 &\mathbb E\Bigg[ w\Lambda_{\mathbb{P}}(m+b)\mathds{1}_{d\mid m+h} \Bigg( \sum_{\substack{e\mid m+h\\(e,d)=1}}
 \mu(e)G_M\left(\frac{\log e}{\alpha_d\log X}\right) \Bigg)^2 \Bigg]\notag\\
 &\qquad=\frac1{\varphi(d)\alpha_d\log X}\left(\mathfrak S_d(\{h,b\})\frac{B_{A_i}(1)}{|A_i|}J_M+o_X(1)
 \right)+R_{d,h,b}, \label{eq:quotientmasterapplication}
\end{align}
where $\sum_{d\in\mathcal D_j}|R_{d,h,b}|\ll_A(\log X)^{-A}$ uniformly in $h,b$.

\noindent We now treat the main term. For $p\mid d$, we have $p>X^\xi>|h-b|$ for sufficiently large $X$. Therefore
\begin{align*}
 \frac{\mathfrak S_d(\{h,b\})}{\varphi(d)} &=\frac{\mathfrak S(\{h,b\})}{d} \prod_{p\mid d}\frac p{p-2}=\frac{\mathfrak S(\{h,b\})}{d} \left(1+O_j(X^{-\xi})\right), \quad \frac1{\varphi(d)}=\frac{1+O_j(X^{-\xi})}{d}.
 \end{align*}
Then by Lemma \ref{lem:singularaverage}, we have
 \begin{align*}
 \frac1{(\log X)^2} \sum_{h\in S\log X}\sum_{b\in A_i\log X} \mathfrak S(\{h,b\})&=s|A_i|+o_X(1).
\end{align*}
The remainder in \eqref{eq:quotientmasterapplication} contributes
\begin{align*}
 &\frac1{M\log X\cdot\mathbb Ew} \sum_{h\in S\log X}\sum_{b\in A_i\log X} \sum_{d\in\mathcal D_j}|R_{d,h,b}|\ll_{A}
 (\log X)^{1-A}=o_X(1).
\end{align*}
Summing \eqref{eq:quotientmasterapplication} and using \eqref{eq:largedivisorsum} and \eqref{eq:prime-first-moment},
\begin{align*}
 \frac1M\mathbb E_w[P_{A_i}V_j] &=\frac{B_{A_i}(1)}M J_Ms \sum_{d\in\mathcal D_j}\frac1{d\alpha_d}+o_X(1)=\frac1M\mathbb E_wP_{A_i}\cdot J_Ms \sum_{d\in\mathcal D_j}\frac1{d\alpha_d}+o_X(1).
\end{align*}
\end{proof}

\begin{proof}[Proof of Proposition \ref{prop:parityroughnumbers}]
Put $s:=|S|$ and define
\begin{align*}
 N_j(m)&:=\sum_{h\in S\log X} \mathds{1}_{\mu^2(m+h)=1}\mathds{1}_{\omega(m+h)=j} \mathds{1}_{P^-(m+h)>X^\xi},
\end{align*}
and put
\begin{align*}
 K_j&:=\begin{cases}K,&j\text{ odd},\\1-K,&j\text{ even},\end{cases}
 \qquad \varepsilon:=\mathbb E_w[(1-K)P_S]+D(K)^{1/2}+M^{-1}.
\end{align*}
We prove, for $1\le j\le\lfloor2/\xi\rfloor$,
\begin{align}
 \mathbb E_w[(1-K_j)N_j]\ll_{s,\xi,j}\varepsilon. \label{eq:factorparityinduction}
\end{align}
The case $j=1$ follows from $N_1\le P_S$. Also, note that $U_j \le jN_j\le jR_\xi(S)$, so by \eqref{eq:externalroughmoments},
\begin{align}
 \mathbb E_wU_j^2+\mathbb E_wN_{j+1}^2 &\ll_{s,\xi,j}1.
 \label{eq:factorcountmoments}
\end{align}
Suppose \eqref{eq:factorparityinduction} holds for $j$. Choose $i=0$ for odd $j$ and $i=1$ for even $j$, so that
\begin{align*}
 \mathbb E_w\left[\left(\frac{P_{A_i}}M-2K_j\right)^2\right] \le D(K).
\end{align*}
By Cauchy--Schwarz,
\begin{align}
 2\mathbb E_wU_j-\frac1M\mathbb E_w[P_{A_i}U_j] &=2\mathbb E_w[(1-K_j)U_j]+\mathbb E_w\left[\left(2K_j-\frac{P_{A_i}}M\right)U_j\right]   \notag\\
 &\le2j\mathbb E_w[(1-K_j)N_j]+D(K)^{1/2}(\mathbb E_wU_j^2)^{1/2}\notag\\
 &\ll_{s,\xi,j}\varepsilon. \label{eq:primequotientlower}
\end{align}
By Lemma \ref{lem:quotientaverages}, \eqref{eqn:expectationofprimesinitial} and $J_M\le2+30/M$,
\begin{align}
 \frac1M\mathbb E_w[P_{A_i}V_j] \le2\mathbb E_wU_j+O_{s,\xi,j}(M^{-1}) \label{eq:sievequotientupper}
\end{align}
for sufficiently large $X$. We next prove the pointwise bound
\begin{align}
 V_j\ge U_j+\xi^2N_{j+1}. \label{eq:sievequotientexcess}
\end{align}
Note in every term of $U_j$, $(m+h)/d>X/d=X^{\alpha_d}$, so its contribution to $V_j$ is one. If $n=m+h$ is counted by $N_{j+1}$, let $p<q$ be the two smallest prime factors of $n$ and put $d=n/(pq)$. Then
\begin{align*}
 (d,pq)=1,\qquad d\le3X^{1-2\xi}\le X^{1-\xi},\qquad d\in\mathcal D_j.
\end{align*}
Note that since $\log p/(\alpha_d\log X)+\log q/(\alpha_d\log X)>1$, we have
\begin{align*}
    \left(1-\frac{2\log p}{\alpha_d \log X} \right)_++\left(1-\frac{2\log q}{\alpha_d \log X} \right)_+ \le \max\left\{\left(1-\frac{2\log p}{\alpha_d \log X}\right)_+,\left(1-\frac{2\log q}{\alpha_d \log X}\right)_+\right\} \le 1-2\xi,
\end{align*}
and
\begin{align*}
 \sum_{e\mid pq}\mu(e)G_M\left(\frac{\log e}{\alpha_d\log X}\right)
 &=1-G_M\left( \frac{\log p}{\alpha_d \log X} \right)-G_M\left( \frac{\log q}{\alpha_d \log X} \right)\\
 &\ge1-\left(1-\frac{2\log p}{\alpha_d \log X}\right)_+-\left(1-\frac{2\log q}{\alpha_d \log X}\right)_+-\frac{12}{M}\\
 &\ge2\xi-\frac{12}{M}\ge\xi,
\end{align*}
by \eqref{eq:GMbounds}. Summing over $h$, we prove \eqref{eq:sievequotientexcess} since $\omega(dpq)=j+1$.
Combining \eqref{eq:primequotientlower}--\eqref{eq:sievequotientexcess},
\begin{align*}
 \frac{\xi^2}{M}\mathbb E_w[P_{A_i}N_{j+1}]
 &\le\frac1M\mathbb E_w[P_{A_i}V_j]
      -\frac1M\mathbb E_w[P_{A_i}U_j]
 \ll_{s,\xi,j}\varepsilon,\\
 2\mathbb E_w[(1-K_{j+1})N_{j+1}]
 &=2\mathbb E_w[K_jN_{j+1}]\\
 &\le\frac1M\mathbb E_w[P_{A_i}N_{j+1}]
      +D(K)^{1/2}(\mathbb E_wN_{j+1}^2)^{1/2}\\
 &\ll_{s,\xi,j}\varepsilon.
\end{align*}
This proves \eqref{eq:factorparityinduction}. To prove Proposition \ref{prop:parityroughnumbers}, the idea is for $m$ outside $\mathcal{Q}_\xi$, we use \eqref{eq:factorparityinduction} by grouping the $m+h$ by $\omega(m+h)=j$.

Every $n\in(X,3X]$ with $P^-(n)>X^\xi$ has fewer than $2/\xi$ prime factors, counted with multiplicity, for sufficiently large $X$. If such an $n=m+h$ is not squarefree, then $m\in\mathcal Q_\xi$. For squarefree $n$ with $j$ prime factors,
\begin{align*}
 \mu(n)\ne1-2K(m)\quad\Longleftrightarrow\quad K_j(m)=0.
\end{align*}
Hence, by \eqref{eq:largesquareexception},
\begin{align*}
 \mathbb P_w(m \in \mathcal B(S,K,\xi)) &\le\mathbb P_w(m \in\mathcal Q_\xi)+\sum_{j=1}^{\lfloor2/\xi\rfloor}
\mathbb E_w[(1-K_j)N_j]\\
 &\ll_{s,\xi} \mathbb E_w[(1-K)P_S]+D(K)^{1/2}+M^{-1},
\end{align*}
and we are done.
\end{proof}

\section{Correlation of Prime Sums}\label{sec:primesumcorrelation}
In this section, we prove Proposition \ref{prop:correlationofprimesums}. Assume \eqref{eqn:elliothalberstam}, fix $0<\xi<1/100$ and $M\ge12/\xi$, and let $w$ be the weight constructed in Proposition \ref{prop:propertiesofsieveweights}. Let $S,T$ be fixed disjoint intervals, each disjoint from every member of $\mathcal I$. Thus $c_1(w)=1$ and $\sum_I\tau_I\le M^{-2}$. Recall
\begin{align*}
 \lambda_G(n):=\sum_{d\mid n}\mu(d) G\left(\frac{\log d}{\log X}\right).
\end{align*}
Fix a real smooth function $f$ on $\mathbb R$ with $f(x)=-x$ for $x\le1/3$ and $f(x)=0$ for $x\ge1$, and put
\begin{align}
 F(x)&:=\sqrt{\xi}f \left(\frac{x}{\sqrt{\xi}} \right), \qquad H(x):=1-x+F(1-x). \label{eq:correlationfunctions}
\end{align}
Note that $F\big|_{[0,\infty)},H\big|_{[0,\infty)}$ are supported in $[0,\sqrt{\xi}]$ and $[0,1-\sqrt{\xi}/3]$, respectively, and
\begin{align}
 -F'(0)&=-H'(0)=1,
 &\int_0^\infty|F'(x)|^2\d x&\ll \xi^{1/2},
 &\int_0^\infty|F''(x)|^2\d x&\ll \xi^{-1/2}. \label{eq:correlationfunctionbounds}
\end{align}

\begin{lem}
\label{lem:correlationidentities}
Put $V(m):=\sum_{h\in S\log X}\lambda_F(m+h)$. Then
\begin{align}
 \mathbb E_w[(V-|S|)^2] &=|S|\int_0^\infty|F'(x)|^2\d x+o_X(1), \label{eq:shortsumvariance}\\
 \mathbb E_w[P_SP_T]+\mathbb E_w\left[P_T\sum_{h\in S\log X}\mu(\rad(m+h))\lambda_F(m+h)
 \right] &=|S|\,|T|+o_X(1). \label{eq:complementarycorrelation}
\end{align}
\end{lem}
\begin{proof}
Put $s:=|S|$ and $t:=|T|$. By Lemmas \ref{lem:sieveproducts} and \ref{lem:singularaverage}, using $2M^{-2}+2\sqrt{\xi}<1$,
\begin{align*}
 \mathbb E_wV&=-sF'(0)+o_X(1)=s+o_X(1),\\
 \mathbb E_wV^2&=s^2F'(0)^2+s\int_0^\infty|F'(x)|^2\d x+o_X(1).
\end{align*}
The two terms in the second line correspond to distinct and equal shifts, respectively. This proves \eqref{eq:shortsumvariance}. Applying Lemmas \ref{lem:sieveproducts} and \ref{lem:singularaverage} with $2M^{-2}+1-\sqrt{\xi}/3<1$, we have
\begin{align}
 \mathbb E_w\left[P_T\sum_{h\in S\log X}\lambda_H(m+h)\right]=-stH'(0)+o_X(1)=st+o_X(1).
 \label{eq:longdivisoraverage}
\end{align}
For $n>1$, put $\Delta_n:=\log(\rad n)/\log X-1$. M\"obius inversion and the substitution $e=(\rad n)/d$ give
\begin{align}
 \lambda_H(n) &=\sum_{d\mid n}\mu(d)\left(1-\frac{\log d}{\log X}\right)+\sum_{d\mid n}\mu(d)F\left(1-\frac{\log d}{\log X}\right)\notag\\
 &=\frac{\Lambda(n)}{\log X}+\mu(\rad n)\lambda_{F(\cdot-\Delta_n)}(n),\label{eq:exactcomplementaryidentity}
\end{align}
where $\Lambda$ is the von Mangoldt function. We will remove the proper prime powers and the shift $\Delta_n$. By
\eqref{eq:mixedweightprimemoment},
\begin{align}
 \mathbb E[w^2P_T^2]\ll_{w,t}1. \label{eq:correlationmixedmoment}
\end{align}
Let $\mathcal E_{\mathrm{pp}}$ be the set of $m\in(X,2X]\cap\mathbb Z$ such that some $m+h$ ($h\in S\log X$) is a proper prime power. There are $O(\sqrt X\log X)$ such powers up to $3X$, so $\#\mathcal{E}_{\text{pp}} \ll_s \sqrt{X} (\log X)^2$, and
\begin{align*}
 \mathbb E_w\left[ P_T\sum_{h\in S\log X}\frac{\Lambda(m+h)-\Lambda_{\mathbb{P}}(m+h)}{\log X}\right]
 &\ll_s(\log X)\frac{(\mathbb E[w^2P_T^2])^{1/2}}{\mathbb Ew} \left(\frac{\#\mathcal E_{\mathrm{pp}}}{X}\right)^{1/2}\\
 &\ll_{w,s,t}\frac{(\log X)^2}{X^{1/4}}=o_X(1).
\end{align*}
To remove the shift $\Delta_n$, first bound the contribution of $m$ in the set
\begin{align*}
 \mathcal E_{\mathrm{sq}}:=\left\{m\in(X,2X]\cap\mathbb Z:\frac{m+h}{\rad(m+h)}>(\log X)^{100}\text{ for some }h\in S\log X\right\}.
\end{align*}
If $n/\rad n>(\log X)^{100}$, then
\begin{align*}
 d:=\prod_{p^a\parallel n}p^{\lfloor a/2\rfloor},\qquad d^2\mid n,\qquad d^2\ge n/\rad n>(\log X)^{100}.
\end{align*}
Therefore,
\begin{align*}
\frac{\#\mathcal E_{\mathrm{sq}}}{X}&\ll_s(\log X)\sum_{(\log X)^{50}<d\le\sqrt{3X}}
\left(\frac1{d^2}+\frac1X\right)
       \ll_s(\log X)^{-49}+(\log X)X^{-1/2}.
\end{align*}
Let $R(m):=\sum_{h\in S\log X}d_2(m+h)$. Since $\Delta_n\le\log3/\log X$ for $\operatorname{rad}n \le n\le3X$, we have
\begin{align*}
 |\lambda_{F(\cdot-\Delta_n)}(n)|+|\lambda_F(n)|&\ll_\xi d_2(n),\\
 \mathbb ER^4&\ll_s\frac{(\log X)^4}{X}\sum_{n\le3X}d_{16}(n) \ll_s(\log X)^{19}.
\end{align*}
H\"older's inequality with exponents $2,4,4$ gives
\begin{align*}
 \mathbb E_w\left[P_T\mathds{1}_{\mathcal E_{\mathrm{sq}}}\sum_{h\in S\log X}|\lambda_{F(\cdot-\Delta_{m+h})}(m+h)-\lambda_F(m+h)|\right]
 &\ll_\xi \frac{(\mathbb E[w^2P_T^2])^{1/2}}{\mathbb Ew} (\mathbb ER^4)^{1/4}\left(\frac{\#\mathcal E_{\mathrm{sq}}}{X}\right)^{1/4}\\
 &\ll_{w,s,t,\xi} (\log X)^{-15/2}+(\log X)^5X^{-1/8}\\
 &=o_X(1).
\end{align*}
For $m \notin \mathcal E_{\mathrm{sq}}$, we have for every $h\in S\log X$,
\begin{align*}
 |\Delta_{m+h}|&\le a_X:=\frac{102\log\log X}{\log X},\\
 |\lambda_{F(\cdot-\Delta_{m+h})}(m+h)-\lambda_F(m+h)| &\le\int_{-a_X}^{a_X} |\lambda_{F'(\cdot-u)}(m+h)|\d u.
\end{align*}
For $|u|\le a_X$ and sufficiently large $X$, the functions $F'(\cdot-u)$ on $[0,\infty)$ are supported in $[0,1/5]$. Multiplication by a fixed smooth cutoff gives extensions with common compact support and derivatives of every order bounded uniformly in $u$. Applying Lemma \ref{lem:sieveproducts} with $r=0$ gives
\begin{align*}
 \mathbb E|\lambda_{F'(\cdot-u)}(m+h)|^2 \ll_\xi(\log X)^{-1}.
\end{align*}
By Cauchy--Schwarz and \eqref{eq:correlationmixedmoment},
\begin{align*}
 \sum_{h\in S\log X}\int_{-a_X}^{a_X} \mathbb E_w[P_T|\lambda_{F'(\cdot-u)}(m+h)|]\d u
 &\le \frac{(\mathbb E[w^2P_T^2])^{1/2}}{\mathbb Ew} \sum_{h\in S\log X}\int_{-a_X}^{a_X} (\mathbb E|\lambda_{F'(\cdot-u)}(m+h)|^2)^{1/2}\d u\\
 &\ll_{w,s,t,\xi} a_X\sqrt{\log X}\ll\frac{\log\log X}{\sqrt{\log X}}=o_X(1).
\end{align*}
Therefore, replacing $\Lambda$ and removing $\Delta_n$ in \eqref{eq:exactcomplementaryidentity} both cost $o_X(1)$ in \eqref{eq:longdivisoraverage}, proving \eqref{eq:complementarycorrelation}.
\end{proof}

\begin{lem}[Removing integers with a small prime factor]
\label{lem:smallprimecontribution}
For all sufficiently large $X$ in terms of $\xi,M$, the fixed intervals and the functions defining $w$, we have
\begin{align}
 \mathbb E_w\Bigg[ P_T\sum_{\substack{h\in S\log X\\P^-(m+h)\le X^\xi}} |\lambda_F(m+h)|\Bigg] \ll_{|S|,|T|}\xi^{1/4}. \label{eq:smallprimecontribution}
\end{align}
\end{lem}

\begin{proof}
Put $s:=|S|$, $t:=|T|$, and $\beta_0:=(\log X)^{-2/3}$. We first prove, uniformly for $\beta_0\le\beta\le\xi$,
\begin{align}
 \mathbb E_w[P_T^2R_{\beta/2}(S)]&\ll_{s,t}\beta^{-1}, \label{eq:roughprimemixed}\\
 \mathbb E_w\Bigg[ \sum_{h\in S\log X}\lambda_F(m+h)^2 \sum_{\substack{p\mid m+h\\p\le X^\beta}}1\Bigg]
 &\ll_s\frac{\beta^2}{\sqrt{\xi}}.
 \label{eq:smallprimesquare}
\end{align}
The implied constants are independent of $\xi$, $M$, and $w$. Choose a fixed real smooth $G$ with $G(0)=1$, supported in $[0,1/10]$ on $[0,\infty)$. Then, for $n>X$,
\begin{align*}
 \mathds{1}_{n\text{ prime}}\le\lambda_G(n)^2, \qquad \mathds{1}_{P^-(n)>X^{\beta/2}}
 &\le\left(\sum_{e\mid n}\mu(e) G\left(\frac{\log e}{\beta\log X}\right)\right)^2.
\end{align*}
Now expand $P_T^2$ into diagonal and off-diagonal terms. Apply Lemma \ref{lem:sieveproducts} with $L_{h,1}=\beta \log X$ for $h \in S \log X$, and $L_{h,1}=\log X$ for $h \in T \log X$. Since
\begin{align*}
 \beta\log X\ge(\log X)^{1/3}, \qquad 2M^{-2}+\frac\beta5+\frac25<1,
\end{align*}
Lemmas \ref{lem:sieveproducts} and \ref{lem:singularaverage} give, uniformly in $\beta$,
\begin{align*}
 \mathbb E_w[P_T^2R_{\beta/2}(S)] &\le\frac{s}{\beta}\left[t\left(\int_0^\infty|G'|^2\right)^2 +t^2\left(\int_0^\infty|G'|^2\right)^3+o_X(1)\right]
 \ll_{s,t}\beta^{-1}.
\end{align*}
This proves \eqref{eq:roughprimemixed}. To prove \eqref{eq:smallprimesquare}, we change the order of summation and fix a prime $p \le X^\beta$. For $0<a\le\xi$, put
\begin{align*}
 F_a(x)&:=\frac{F(x)-F(x+a)}a=-\int_0^1F'(x+va)\d v,\\
 \int_0^\infty|F_a'(x)|^2\d x
 &\le\int_0^1\int_0^\infty|F''(x+va)|^2\d x\d v
 \le\int_0^\infty|F''(x)|^2\d x\ll \xi^{-1/2},
\end{align*}
and set $F_0=-F'$ by continuity. These functions are supported in $[0,\sqrt{\xi}]$ on $\mathbb{R}_{\ge 0}$. Since for $j \ge 0$,
\begin{align*}
F_a^{(j)}(x)=-\int_0^1 F^{(j+1)}(x+va)\d v,
\end{align*}
a fixed smooth cutoff provides extensions with common compact support and derivatives of every order bounded uniformly for $0 \le a \le \xi$. For a prime $p \le X^\xi$, put $a_p:=\log p/\log X$. If $p\mid n$, we have
\begin{align}
 \lambda_F(n)=\sum_{\substack{e \mid n\\ (e,p)=1}} \mu(e)F\left( \frac{\log e}{\log X} \right)+\sum_{\substack{e \mid n\\(e,p)=1}} \mu(pe) F \left( \frac{\log(pe)}{\log X} \right)=a_p\sum_{\substack{e\mid n\\(e,p)=1}}
\mu(e)F_{a_p}\left(\frac{\log e}{\log X}\right).
 \label{eq:divisordifferenceidentity}
\end{align}
For $p\le X^\beta$, apply Lemma \ref{lem:sieveproducts} with weight $w$, $d=p$, distinguished shift $h$, no retained prime, and
\begin{align*}
 B_1=B_2=\{h\},\qquad F_1=F_2=F_{a_p},\qquad L_{h,p}=\log X.
\end{align*}
Here
\begin{align*}
 w_{\{h\}}=w,\quad \rho_p=\frac1{p-1},\quad
 &\mathfrak S_p(\{h\})=1,\quad c_1(w)=1,\quad R_p=0,\\
 \frac{\log p}{\log X}+2\sqrt{\xi}+2M^{-2}&\le\xi+2\sqrt{\xi}+2M^{-2}<1.
\end{align*}
Therefore, uniformly in $p\le X^\beta$ and $h\in S\log X$,
\begin{align*}
 \mathbb E_w\Bigg[\mathds{1}_{p\mid m+h}\Bigg(\sum_{\substack{e\mid m+h\\(e,p)=1}}
     \mu(e)F_{a_p}\left(\frac{\log e}{\log X}\right)\Bigg)^2 \Bigg]
 &= \frac1{(p-1)\log X} \left(\int_0^\infty|F_{a_p}'(x)|^2\d x+o_X(1)\right)\\
 &\ll\frac1{(p-1)\sqrt{\xi}\log X}.
\end{align*}
Using \eqref{eq:divisordifferenceidentity} and partial summation,
\begin{align*}
 \mathbb E_w\Bigg[\sum_{h\in S\log X}\lambda_F(m+h)^2\sum_{\substack{p\mid m+h\\p\le X^\beta}}1\Bigg]
 &\ll_s\frac1{\sqrt{\xi}}\sum_{p\le X^\beta}\frac{a_p^2}{p-1}\\
 &\ll_s\frac1{\sqrt{\xi}(\log X)^2}\sum_{p\le X^\beta}\frac{(\log p)^2}{p-1}
 \ll_s\frac{\beta^2}{\sqrt{\xi}},
\end{align*}
proving \eqref{eq:smallprimesquare}. Applying Cauchy--Schwarz in $m,h$ gives
\begin{align*}
 \mathbb E_w\Bigg[P_T\sum_{\substack{h\in S\log X\\X^{\beta/2}<P^-(m+h)\le X^\beta}}|\lambda_F(m+h)|\Bigg]
 &\le \bigl(\mathbb E_w[P_T^2R_{\beta/2}(S)]\bigr)^{1/2} \Bigg(\mathbb E_w\Bigg[
 \sum_{h\in S\log X}\lambda_F(m+h)^2 \sum_{\substack{p\mid m+h\\p\le X^\beta}}1\Bigg]\Bigg)^{1/2}\\
 &\ll_{s,t}\frac{\beta^{1/2}}{\xi^{1/4}}.
\end{align*}
Sum over $\beta=2^{-j}\xi$, $0 \le j \le \lfloor \log(\xi/\beta_0)/\log 2 \rfloor$, and contributions from $X^{\beta_0}<P^-(m+h) \le X^{\xi}$ for any $\xi \ge \beta_0$ are removed using
\begin{align*}
 \sum_{j\ge0}\frac{\xi^{1/2}}{2^{j/2}\xi^{1/4}}\ll\xi^{1/4}.
\end{align*}
It remains to bound $P^-(m+h) \le X^{\beta_0}$. \eqref{eq:smallprimesquare} at
$\beta=\beta_0$ and \eqref{eq:externalprimemoments} give
\begin{align*}
 \mathbb E_w\Bigg[ P_T\sum_{\substack{h\in S\log X\\P^-(m+h)\le X^{\beta_0}}} |\lambda_F(m+h)|\Bigg]
 &\le \bigl(\#(S\log X\cap\mathbb Z)\mathbb E_wP_T^2\bigr)^{\frac12} \Bigg(\mathbb E_w\Bigg[
 \sum_{h\in S\log X}\lambda_F(m+h)^2 \sum_{\substack{p\mid m+h\\p\le X^{\beta_0}}}1\Bigg]\Bigg)^{\frac12}\\
 &\ll_{s,t}\frac{\beta_0\sqrt{\log X}}{\xi^{1/4}} =\frac{O_{s,t}((\log X)^{-1/6})}{\xi^{1/4}}
 \le\xi^{1/4},
\end{align*}
for sufficiently large $X$. This proves \eqref{eq:smallprimecontribution} and we are done.
\end{proof}

\begin{proof}[Proof of Proposition \ref{prop:correlationofprimesums}]
Put $s:=|S|$, $t:=|T|$, and $\mathcal B:=\mathcal B(S,K,\xi)$. If $m\notin\mathcal B$ and $h \in S \log X \cap \mathbb{Z}$ satisfies $P^-(m+h)>X^\xi$, then $\mu(m+h)=1-2K(m)\in\{-1,1\}$, and so $\mu(\rad(m+h))=1-2K(m)$.\\
Every $X<n\le3X$ with $P^-(n)>X^\xi$ has fewer than $2/\xi$ prime factors, counted with multiplicity, for sufficiently large $X$. Hence
\begin{align*}
 |\lambda_F(n)|\le2^{2/\xi}\sup_{x\ge0}|F(x)|\ll_\xi1.
\end{align*}
By H\"older's inequality and \eqref{eq:externalroughmoments}--\eqref{eq:externalprimemoments}, note that
\begin{align*}
 \mathbb E_w[P_TR_\xi(S)\mathds{1}_{\mathcal B}] &\le (\mathbb E_wP_T^4)^{1/4} (\mathbb E_wR_\xi(S)^4)^{1/4}
 \mathbb P_w(m\in\mathcal B)^{1/2}\ll_{s,t,\xi}\mathbb P_w(m\in\mathcal B)^{1/2}.
\end{align*}
Using the above observations and Lemma \ref{lem:smallprimecontribution}, we obtain
\begin{align*}
 &\left|\mathbb E_w\left[ P_T\sum_{h\in S\log X} \bigl(\mu(\rad(m+h))-(1-2K)\bigr)\lambda_F(m+h)
 \right]\right|\\
 &\le 2\mathbb E_w\Bigg[ P_T\sum_{\substack{h\in S\log X\\P^-(m+h)\le X^\xi}} |\lambda_F(m+h)|\Bigg]
 +O_\xi\bigl(\mathbb E_w[P_TR_\xi(S)\mathds{1}_{\mathcal B}]\bigr)\\
 &\le C_{s,t}\xi^{1/4} +C_{s,t,\xi}\mathbb P_w(m\in\mathcal B)^{1/2}.
\end{align*}
Substitution into \eqref{eq:complementarycorrelation} gives
\begin{align*}
 \mathbb E_w[P_SP_T]+ \mathbb E_w[(1-2K)P_TV] &=st+O_{s,t}(\xi^{1/4})+O_{s,t,\xi}\bigl(\mathbb P_w(m\in\mathcal B)^{1/2}\bigr) +o_X(1).
\end{align*}
By \eqref{eq:shortsumvariance} and \eqref{eq:correlationfunctionbounds},
\begin{align*}
 |\mathbb E_w[(1-2K)P_T(V-s)]| &\le(\mathbb E_wP_T^2)^{1/2} (\mathbb E_w[(V-s)^2])^{1/2} \ll_{s,t}\xi^{1/4}+o_X(1),
\end{align*}
and by \eqref{eq:externalroughmoments},
\begin{align*}
 s\mathbb E_w[(1-2K)P_T]
 &=st-2s\mathbb E_w[KP_T]+o_X(1).
\end{align*}
Combining these estimates and taking $X$ sufficiently large to absorb the terms $o_X(1)$ gives
\begin{align*}
 \left|\mathbb E_w[P_SP_T]-2s\mathbb E_w[KP_T]\right|\le C_{s,t}\xi^{1/4}+C_{s,t,\xi}\mathbb P_w(m\in\mathcal B(S,K,\xi))^{1/2},
\end{align*}
and we are done.
\end{proof}

\subsubsection*{Acknowledgements} The author would like to thank Jori Merikoski for introducing him to the problem of limit points of normalised prime gaps in the summer of 2024, and James Maynard for many helpful comments on the manuscript. The research is funded by the Oxford--Croucher Scholarship.
\subsubsection*{AI Declaration} The main ideas of this manuscript were generated from extended conversations with ChatGPT 6.3 Astra. The author reorganised the arguments and drafted the manuscript, except for the TikZ
code in Section 2, which ChatGPT 6.3 Astra generated. The author also used ChatGPT 6 Pro and ChatGPT 6.3 Astra to review earlier (human) drafts. ChatGPT 6 Pro also assisted with language editing, including suggestions on grammar and wording.
\setcitestyle{numbers}
\bibliographystyle{alpha}
\bibliography{zotero,bibliography}

@article{BanksFreibergMaynard2016LimitPoints,
  author  = {Banks, William D. and Freiberg, Tristan and Maynard, James},
  title   = {On limit points of the sequence of normalized prime gaps},
  journal = {Proceedings of the London Mathematical Society},
  year    = {2016},
  volume  = {113},
  number  = {4},
  pages   = {515--539},
  doi     = {10.1112/plms/pdw036}
}

@incollection{Erdos1955PrimeDistribution,
  author    = {Erd{\H{o}}s, Paul},
  title     = {Some problems on the distribution of prime numbers},
  booktitle = {Teoria dei numeri},
  publisher = {C.I.M.E.},
  year      = {1955},
  note      = {8 pp.},
  url       = {https://users.renyi.hu/~p_erdos/1955-12.pdf}
}

@incollection{GoldstonLedoan2015LimitPoints,
  author    = {Goldston, Daniel A. and Ledoan, Andrew H.},
  title     = {Limit points of the sequence of normalized differences
               between consecutive prime numbers},
  booktitle = {Analytic Number Theory},
  editor    = {Pomerance, Carl and Rassias, Michael Th.},
  publisher = {Springer},
  address   = {Cham},
  year      = {2015},
  pages     = {115--125},
  doi       = {10.1007/978-3-319-22240-0_8}
}

@article{GoldstonPintzYildirim2009PrimesInTuples,
  author  = {Goldston, Daniel A. and Pintz, J{\'a}nos
             and Y{\i}ld{\i}r{\i}m, Cem Y.},
  title   = {Primes in tuples. {I}},
  journal = {Annals of Mathematics},
  year    = {2009},
  volume  = {170},
  number  = {2},
  pages   = {819--862},
  doi     = {10.4007/annals.2009.170.819}
}

@article{HildebrandMaier1988PrimeGaps,
  author  = {Hildebrand, A. and Maier, H.},
  title   = {Gaps between prime numbers},
  journal = {Proceedings of the American Mathematical Society},
  year    = {1988},
  volume  = {104},
  number  = {1},
  pages   = {1--9}
}

@article{Pintz2018NormalizedPrimeGaps,
  author        = {Pintz, J{\'a}nos},
  title         = {A note on the distribution of normalized prime gaps},
  journal       = {Acta Arithmetica},
  year          = {2018},
  volume        = {184},
  number        = {4},
  pages         = {413--418},
  doi           = {10.4064/aa171127-15-8},
  eprint        = {1510.04577},
  archivePrefix = {arXiv},
  primaryClass  = {math.NT}
}

@incollection{Pintz2016PolignacNumbers,
  author    = {Pintz, J{\'a}nos},
  title     = {{Polignac} numbers, conjectures of {Erd{\H{o}}s} on gaps
               between primes, arithmetic progressions in primes,
               and the bounded gap conjecture},
  booktitle = {From Arithmetic to Zeta-Functions},
  editor    = {Sander, J{\"u}rgen and Steuding, J{\"o}rn and Steuding, Rasa},
  publisher = {Springer},
  address   = {Cham},
  year      = {2016},
  pages     = {367--384},
  doi       = {10.1007/978-3-319-28203-9_22}
}

@incollection{Ricci1956Recherches,
  author    = {Ricci, G.},
  title     = {Recherches sur l'allure de la suite
               {$\{(p_{n+1}-p_n)/\log p_n\}$}},
  booktitle = {Colloque sur la Th{\'e}orie des Nombres, Bruxelles, 1955},
  publisher = {Georges Thone; Masson et Cie},
  address   = {Li{\`e}ge; Paris},
  year      = {1956},
  pages     = {93--106}
}

@article{Westzynthius1931Verteilung,
  author  = {Westzynthius, E.},
  title   = {{\"U}ber die {Verteilung} der {Zahlen}, die zu den $n$
             ersten {Primzahlen} teilerfremd sind},
  journal = {Commentationes Physico-Mathematicae},
  year    = {1931},
  volume  = {5},
  number  = {25},
  pages   = {1--37}
}

@article{Zhang2014BoundedGaps,
  author  = {Zhang, Yitang},
  title   = {Bounded gaps between primes},
  journal = {Annals of Mathematics},
  year    = {2014},
  volume  = {179},
  number  = {3},
  pages   = {1121--1174},
  doi     = {10.4007/annals.2014.179.3.7}
}

@misc{elliott1970conjecture,
  title={A Conjecture in Prime Number Theory Symposia Mathematica, Vol. IV (INDAM, Rome, 1968/69)},
  author={Elliott, Peter DTA and Halberstam, Heini},
  year={1970},
  publisher={London: Academic Press}
}

@misc{Lin26,
  author       = {Lin, Yongxi},
  title        = {Limit points of normalised prime gaps:
                  the constant {25/74}},
  year         = {2026},
  howpublished = {{Lean 4} formalisation, {GitHub} repository},
  note         = {\url{https://github.com/CoolRmal/erdos5-limit-points}
                  (accessed 25 December 2026)}
}

@article{Bombieri1976Asymptotic,
  author  = {Bombieri, Enrico},
  title   = {The asymptotic sieve},
  journal = {Mem. Accad. Naz. Sci. XL},
  volume  = {1/2},
  year    = {1976},
  pages   = {243--269},
  url     = {https://media.accademiaxl.it/memorie/S5-VI-II-1975-1976/Bombieri243-269.pdf}
}

@misc{Benatar2021Polignac,
  author       = {Benatar, Jacques},
  title        = {{Goldbach} versus de {Polignac} numbers},
  year         = {2021},
  howpublished = {Preprint, arXiv:1505.03104v3},
  eprint       = {1505.03104v3},
  archivePrefix = {arXiv},
  url          = {https://arxiv.org/abs/1505.03104v3}
}

@article{openai_positive_2026,
	title = {Positive lower density of large prime gaps},
	url = {https://github.com/openai/math/blob/main/preprints/Positive-lower-density-of-large-prime-gaps-September-25-2026/main.pdf},
	language = {en},
	author = {OpenAI},
	year = {2026},
}

@article{gallagher_distribution_1976,
	title = {On the distribution of primes in short intervals},
	volume = {23},
	copyright = {http://onlinelibrary.wiley.com/termsAndConditions\#vor},
	issn = {0025-5793, 2041-7942},
	url = {https://onlinelibrary.wiley.com/doi/abs/10.1112/S0025579300016442},
	doi = {10.1112/S0025579300016442},
	language = {en},
	number = {1},
	urldate = {2026-02-16},
	journal = {Mathematika},
	author = {Gallagher, P. X.},
	month = jun,
	year = {1976},
	pages = {4--9},
}

@article{maynard_small_2015,
	title = {Small gaps between primes},
	issn = {0003-486X},
	url = {https://annals.math.princeton.edu/2015/181-1/p07},
	doi = {10.4007/annals.2015.181.1.7},
	language = {en},
	urldate = {2026-01-30},
	journal = {Annals of Mathematics},
	author = {Maynard, James},
	month = jan,
	year = {2015},
	pages = {383--413},
}

@article{merikoski_limit_2020,
	title = {Limit points of normalized prime gaps},
	volume = {102},
	issn = {0024-6107, 1469-7750},
	url = {http://arxiv.org/abs/1811.03008},
	doi = {10.1112/jlms.12314},
	language = {en},
	number = {1},
	urldate = {2024-06-24},
	journal = {Journal of the London Mathematical Society},
	author = {Merikoski, Jori},
	month = aug,
	year = {2020},
	note = {arXiv:1811.03008 [math]},
	pages = {99--124},
}
\end{document}